\documentclass[11pt,a4paper]{article}
\usepackage[T1]{fontenc}
\usepackage[utf8]{inputenc}
\usepackage{lmodern}
\usepackage[margin=2.6cm]{geometry}
\usepackage{amsmath,amssymb,amsthm}
\usepackage{enumitem}
\usepackage[numbers,sort&compress]{natbib}

\usepackage{booktabs}
\usepackage[skip=6pt]{caption}
\usepackage{graphicx}
\usepackage{microtype}
\usepackage{pgfplots}
\pgfplotsset{compat=1.18}
\usepackage{hyperref}
\hypersetup{colorlinks=true,linkcolor=blue!50!black,citecolor=blue!50!black,urlcolor=blue!50!black,
  pdftitle={Cardinality-Constrained Bilevel Hyperparameter Learning with Feature-Wise Penalties: Optimal Value and Local Minimizers},pdfauthor={Michal Cervinka}}
\theoremstyle{plain}
\newtheorem{theorem}{Theorem}[section]
\newtheorem{lemma}[theorem]{Lemma}
\newtheorem{proposition}[theorem]{Proposition}
\newtheorem{corollary}[theorem]{Corollary}
\theoremstyle{definition}
\newtheorem{assumption}[theorem]{Assumption}
\newtheorem{definition}[theorem]{Definition}
\newtheorem{example}[theorem]{Example}
\newtheorem{remark}[theorem]{Remark}
\newcommand{\R}{\mathbb{R}}
\newcommand{\eqdef}{:=}
\title{Cardinality-Constrained Bilevel Hyperparameter Learning with Feature-Wise Penalties: Optimal Value and Local Minimizers}
\author{Michal \v{C}ervinka\thanks{Faculty of Economics and Administration, University of Pardubice, Studentsk\'a 95, 532~10 Pardubice, Czech Republic. E-mail: \href{mailto:michal.cervinka@upce.cz}{michal.cervinka@upce.cz}, ORCID: \href{https://orcid.org/0000-0002-4661-5444}{0000-0002-4661-5444}.}}
\date{}

\begin{document}
\maketitle

\begin{abstract}
\noindent We study bilevel hyperparameter learning with one penalty per feature and a cardinality constraint. For many convex training losses, the optimal value is the same for all separable convex penalties that vanish only at zero. It is the value of a cardinality-constrained problem with sign conditions, and the optimistic and pessimistic values coincide. For ridge penalties, the upper-level objective jumps at ties between supports. For generic continuous targets and training losses of generalized linear models, these jumps do not create local minimizers. Every local minimizer selects a single support, corresponds to a nondegenerate local minimizer of a smooth problem on this support, and yields local minimizers for all these penalties. The Karush--Kuhn--Tucker conditions are generically necessary, although constraint qualifications can fail at feasible points. If features share a penalty, the optimal value can depend on its form, and jumps can create local minimizers. For one or two penalty groups, these conditions remain generically necessary under mild assumptions on the dimensions, also for cross-validation with sufficiently large blocks. For least squares, linear systems yield all local minimizers. A pruned enumeration solves instances with 100 features and five nonzero coefficients.


\end{abstract}

\section{Introduction}

Hyperparameter learning is often modelled as a bilevel problem \citep{dempe2002,franceschi2018}. An upper-level (validation) loss is minimized over hyperparameters $\theta$, and the model weights solve a lower-level (training) problem parametrized by $\theta$. Hypergradient methods \citep{pedregosa2016,bertrand2020} require a unique lower-level solution that is at least weakly differentiable in $\theta$. For locally Lipschitz continuous solutions, subgradient methods can be derived by variational analysis \citep{perezaros2026}. Nonsmooth lower levels have been treated by smoothing \citep{alcantara2025} and by Karush--Kuhn--Tucker (KKT) reformulations as mathematical programs with equilibrium constraints \citep{kunapuli2008}. For support vector classification, a tailored Mangasarian--Fromovitz constraint qualification holds at every feasible point of such a reformulation \citep{li2022}. Other approaches use the value function of the lower level \citep{outrata1990,ye1995,ye2023}. Penalties for groups of features or for each feature are considered in \citep{wu2021,vandewiel2021,perezaros2026}. Conditions for the existence of optimal penalties in multi-penalty Tikhonov regularization are given in \citep{holler2018}. Learned penalties can overfit the validation data \citep{bao2021}. For the elastic net, the validation loss is a piecewise rational function of the penalties \citep{balcan2022}. Already for a single ridge penalty, the cross-validation loss can have several local minimizers \citep{stephenson2021}. In these works, the lower level has no combinatorial constraint. Here, the lower level is a regression problem with feature-wise ridge weights $\theta_i$ and the constraint $\|w\|_0\le\kappa$. Best-subset selection with and without shrinkage is a well-studied single-level problem \citep{bertsimas2016,mazumder2023}. There, the budget and a scalar ridge weight are usually chosen by cross-validation \citep{corywright2023}. If feature-wise ridge penalties are chosen on the training data with a fixed sum of reciprocals, the result is a lasso solution \citep{grandvalet1998}. For orthogonal designs, adaptive lasso and generalized ridge estimators coincide if their penalties minimize the same model selection criterion \citep{ohishi2020}. For least squares without a cardinality constraint, the set of all ridge solutions with positive feature-wise penalties is known from Bayesian regression. It is described by sign conditions \citep{chamberlain1976}, and it contains no two vectors in opposite orthants \citep{leamer2016}.

Our main message is the following. With one penalty per feature, the optimal value is the same for all convex penalties $p_i$ with $p_i(0)=0$ and $p_i(s)>0$ for $s\ne0$, for instance for ridge and $\ell_1$ penalties. It equals the value of a cardinality-constrained problem on the validation data with one sign condition per feature (Theorem~\ref{thm:coeff}). The result holds for differentiable convex training losses that are strictly convex and attain their minimum on every support, and also without the cardinality constraint. It needs no genericity and does not depend on the choice between the optimistic and the pessimistic solution. The optimal value is attained for $\ell_1$ penalties, but not always for ridge penalties. For a fixed support, the proof solves the optimality conditions of the lower level for the penalties, as in \citep{chamberlain1976} and in inverse optimization. The new points are the extension to general losses and penalties, the exclusion of all other supports, the equality of the optimistic and the pessimistic value, and the transfer of local minimizers between penalties. The training data enter only through the sign conditions. This explains why feature-wise penalties can overfit the validation data (Section~\ref{sec:exact}).

Theorem~\ref{thm:coeff} yields the optimal value, but it does not describe methods that work with the penalties, such as hypergradient methods. They aim at local minimizers of the discontinuous upper-level objective. Moreover, the theorem does not extend to shared penalties and to cross-validation. We therefore also study the upper-level objective as a function of the penalties. For ridge penalties, the local minimizers have a simple structure. We show this for generalized linear models, for instance for least-squares, logistic and Poisson regression, and for generic targets in an open set. Binary labels and counts are not generic in this sense (Remark~\ref{rem:losses}). The upper-level objective jumps at region boundaries, but for generic data, these boundaries do not create local minimizers. Every local minimizer selects a unique support $S$, and the penalties on $S$ are a local minimizer of a smooth problem in $\kappa$ variables (Theorem~\ref{thm:localmin}). For least squares, this problem has at most $2^{\kappa-1}$ local minimizers, and at most one for each sign pattern of the coefficients (Lemma~\ref{lem:signs}). All these minimizers yield local minimizers with the same coefficients for every other penalty of this kind (Theorem~\ref{thm:coeff}(d)). For an open set of data, every support contributes local minimizers (Example~\ref{exm:many}). If features share a penalty, the optimal value can be larger and can depend on the form of the penalty (Example~\ref{exm:gap}), and region boundaries can create additional local minimizers (Example~\ref{exm:jump}). For one or two penalty groups, the KKT conditions are still generically necessary under mild assumptions on the dimensions (Theorem~\ref{thm:scalarkkt}). This also holds for cross-validation with sufficiently large blocks (Theorem~\ref{thm:cv}). There, jumps can create local minimizers even with one penalty per feature (Example~\ref{exm:cv}).

KKT reformulations of cardinality constraints \citep{burdakov2016,cervinka2016} and stationarity concepts for sparse optimization \citep{beckeldar2013} do not identify the global minimizers of the lower level. Already for convex lower levels, a local minimizer of the KKT reformulation need not yield a local minimizer of the bilevel problem \citep{dempedutta2012}. Bilevel problems with discrete variables in the lower level are studied in \citep{koeppe2010}, with regions of stability in \citep{fanghaeneldempe2009} and under partial calmness in \citep{dempemefo2018}. Our reformulation consists of one smooth problem for each region and is thus related to disjunctive optimization \citep{jongen1997}. Generic nondegeneracy of minimizers is known for parametrized nonlinear programs \citep{spingarn1979} and for semialgebraic problems \citep{drusvyatskiy2016}. For sparsity-constrained problems, the constraint is generically active at all local minimizers \citep{laemmel2022}. For $\ell_0$-penalized least squares, every support yields a local minimizer \citep{nikolova2013}. The generic structure of bilevel problems with a continuous lower level is studied in \citep{allendestill2013} and, for one upper-level variable, in \citep{jongenshikhman2012,ke2022}. For semialgebraic lower levels without constraints, the critical points are generically nondegenerate for almost all values of the upper-level variables \citep{bolte2026}. For an unconstrained lower level with one variable, the bilevel problem generically reduces to a nondegenerate problem in which ties lead to smooth inequality constraints \citep{dempeguenzel2009}. There, all defining functions are generic, whereas here only the targets vary. Apart from the special cases mentioned above, we are not aware of earlier versions of our main results.

The main results are Theorems~\ref{thm:coeff}, \ref{thm:kktgeneric}, \ref{thm:localmin}, \ref{thm:scalarkkt} and~\ref{thm:cv}. In all genericity results, only the targets are generic, and the designs are fixed. Section~\ref{sec:exact} contains the numerical results. All theorems are proved in the text, except for one part of the proof of Theorem~\ref{thm:kktgeneric}. This part and the proofs of all lemmas and propositions are given in Sect.~\ref{S-sec:sproofs} of the appendix. It also contains further examples (Sect.~\ref{S-sec:sexamples}) and the numerical details (Sect.~\ref{S-sec:snum}).

We use the following notation. For $S\subseteq\{1,\dots,n\}$, $S^c$ is its complement and $X_S$ the submatrix of a matrix $X$ formed by the columns in $S$. We write $S\div S'\eqdef(S\setminus S')\cup(S'\setminus S)$ for the symmetric difference of two sets. For $v\in\R^n$, $v_S\in\R^{|S|}$ is the subvector indexed by $S$. The symbol $w_S$ is reserved for the ridge solution in \eqref{eq:wS}. We write $e_i$ for unit vectors, $\circ$ for the componentwise product and $\|\cdot\|$ for the Euclidean norm. A \emph{support} is a set $S$ with $|S|=\kappa$, unless stated otherwise.

\section{Preliminaries}\label{sec:prelim}

\subsection{The bilevel problem and assumptions}\label{sec:bilevel}

For $\theta\in\R^n_{\ge0}$, the lower-level problem is
\[
\text{(LL)} \;\; \min_w \; g(w) + \tfrac12 \sum_{i=1}^n \theta_i w_i^2 \;\; \text{s.t.} \;\; \|w\|_0 \le \kappa, \quad g(w)\eqdef\psi(X^{tr}w)-t^{tr\top}X^{tr}w,
\]
with training data $X^{tr}\in\R^{m_{tr}\times n}$, $t^{tr}\in\R^{m_{tr}}$, a fixed budget $\kappa$ and a $C^\infty$ function $\psi:\R^{m_{tr}}\to\R$ whose Hessian is positive definite everywhere. With validation data $X^{val}\in\R^{m_{val}\times n}$, $t^{val}\in\R^{m_{val}}$ and a $C^\infty$ function $L_0:\R^n\to\R$, the upper-level problem is
\[
\text{(UL)} \qquad \min_{\theta \ge 0} \; L(w^*(\theta)), \qquad L(w)\eqdef L_0(w)-t^{val\top}X^{val}w,
\]
where $w^*(\theta)$ is a global minimizer of (LL). The choice among several global minimizers is fixed in Definition~\ref{def:regions}. The range $\mathcal T_\psi\eqdef\{\nabla\psi(z):z\in\R^{m_{tr}}\}$ of the gradient is open by the inverse function theorem. Throughout, we assume $t^{tr}\in\mathcal T_\psi$. Then (LL) has a solution also if some $\theta_i$ vanish. For least squares, $\mathcal T_\psi=\R^{m_{tr}}$, and this is no restriction. The phrase ``for almost every $t^{tr}$'' means for all $t^{tr}\in\mathcal T_\psi$ except for a set of Lebesgue measure zero.

The designs $X^{tr}$ and $X^{val}$ are fixed and satisfy the assumptions stated for them below. Genericity of $t^{tr}$ is with respect to Lebesgue measure on $\mathcal T_\psi$. Genericity of $t^{val}$ is with respect to Lebesgue measure on $\R^{m_{val}}$ for each fixed generic $t^{tr}$. The exceptional set for $t^{val}$ may depend on $t^{tr}$. Genericity of $t^{val}$ is used in Lemma~\ref{lem:generic}, in Theorem~\ref{thm:localmin} and in Theorem~\ref{thm:restricted}(d). The other genericity results require only generic training targets. In Theorem~\ref{thm:cv}, the targets of all blocks are generic. Theorems~\ref{thm:coeff} and~\ref{prop:cq} and Proposition~\ref{thm:tiestructure} require no genericity.

For $\psi(z)=\tfrac12\|z\|^2$ and $L_0(w)=\tfrac12\|X^{val}w\|^2$, we add the constants $\tfrac12\|t^{tr}\|^2$ and $\tfrac12\|t^{val}\|^2$ and obtain the squared losses $g(w)=\tfrac12\|t^{tr}-X^{tr}w\|^2$ and $L(w)=\tfrac12\|t^{val}-X^{val}w\|^2$ with $\mathcal T_\psi=\R^{m_{tr}}$. Unless stated otherwise, the examples use these losses. Logistic regression corresponds to $\psi(z)=\sum_k\log(1+e^{z_k})$ and $\mathcal T_\psi=(0,1)^{m_{tr}}$, and Poisson regression to $\psi(z)=\sum_ke^{z_k}$ and $\mathcal T_\psi=(0,\infty)^{m_{tr}}$.

\begin{assumption}\label{ass:standing}
We have $1\le\kappa<n$, and every set of at most $\kappa$ columns of $X^{tr}$ is linearly independent.
\end{assumption}

\begin{assumption}\label{ass:genpos}
Every set of at most $\min(m_{tr},n)$ columns of $X^{tr}$ is linearly independent.
\end{assumption}

\begin{assumption}\label{ass:kruskal}
(a) Every set of at most $\min(n,3\kappa)$ columns of $X^{tr}$ is linearly independent. (b) Every set of at most $\min(n,2\kappa)$ columns of $X^{val}$ is linearly independent.
\end{assumption}

Assumption~\ref{ass:standing} holds throughout the paper. It holds generically if $m_{tr}\ge\kappa$. Assumption~\ref{ass:genpos} holds for generic designs of any size. It is used only for budgets $\kappa>(n+1)/2$ in Section~\ref{sec:cq}. Assumption~\ref{ass:kruskal} holds generically if $m_{tr}\ge\min(n,3\kappa)$ and $m_{val}\ge\min(n,2\kappa)$. Part~(a) is used in Sections~\ref{sec:ties} and~\ref{sec:restricted}, part~(b) in Lemma~\ref{lem:generic}, in Theorem~\ref{thm:localmin} and in Theorem~\ref{thm:restricted}(d).

\subsection{Per-support problems}\label{sec:persupport}

The function $z\mapsto\psi(z)-t^{tr\top}z$ is strictly convex on $\R^{m_{tr}}$. Since $t^{tr}\in\mathcal T_\psi$, its gradient vanishes at some point, which is its unique minimizer. By convexity, the function grows at least linearly away from this point, so its sublevel sets are bounded. Let $S\subseteq\{1,\dots,n\}$ with $|S|\le\kappa$, and let $\mathrm{supp}\,w\eqdef\{i:w_i\ne0\}$ for $w\in\R^n$. By Assumption~\ref{ass:standing}, $g$ is therefore strictly convex on the vectors supported in $S$, i.e.\ with $\mathrm{supp}\,w\subseteq S$, and attains its minimum over these vectors. Let
\[
f_S(\theta) \;\eqdef\; \min\Big\{g(w)+\tfrac12\sum_{i\in S}\theta_iw_i^2:\ \mathrm{supp}\,w\subseteq S\Big\},\qquad\theta\in\R^n_{\ge0}.
\]
Enlarging $S$ does not increase $f_S$, so the optimal value of (LL) is $V(\theta)\eqdef\min_{|S|=\kappa}f_S(\theta)$.

\begin{lemma}\label{lem:persupport}
Let $|S|\le\kappa$. For every $\theta\ge0$, the problem defining $f_S(\theta)$ has a unique solution. The subvector $w_S(\theta)$ of this solution indexed by $S$ is the unique solution $w\in\R^{|S|}$ of
\begin{equation}\label{eq:wS}
X^{tr\top}_S\big(t^{tr}-\nabla\psi(X^{tr}_Sw)\big)=\theta_S\circ w .
\end{equation}
The maps $w_S$ and $f_S$ have $C^\infty$ extensions in $(\theta,t^{tr})$ to an open neighbourhood of $\R^n_{\ge0}\times\mathcal T_\psi$ such that \eqref{eq:wS} holds and $M_S(\theta_S)\eqdef X^{tr\top}_S\nabla^2\psi(X^{tr}_Sw_S(\theta))X^{tr}_S+\operatorname{diag}(\theta_S)$ is positive definite.
\end{lemma}

For every $S$ with $|S|\le\kappa$, Lemma~\ref{lem:persupport} provides an open neighbourhood of $\R^n_{\ge0}\times\mathcal T_\psi$. Let $\mathcal D$ be the set of all $\theta\in\R^n$ for which $(\theta,t^{tr})$ lies in all these neighbourhoods. Since there are finitely many sets $S$, $\mathcal D$ is open, and it contains $\R^n_{\ge0}$. Hence derivatives with respect to $\theta$ are also defined at points with $\theta_i=0$. For $U\subseteq\{1,\dots,n\}$ (possibly empty) with $|U|\le\kappa$ and $\theta\in\mathcal D$, we write $\hat w_U(\theta)\in\R^n$ for the vector with the components $w_U(\theta)$ in $U$ and zeros in $U^c$, $r_U(\theta_U)\eqdef t^{tr}-\nabla\psi(X^{tr}\hat w_U(\theta))$ for the residual and
\[
\Pi_U(\theta_U)\eqdef I-\nabla^2\psi(X^{tr}\hat w_U(\theta))X^{tr}_UM_U(\theta_U)^{-1}X^{tr\top}_U ,
\]
with $\Pi_\emptyset\eqdef I$. Then \eqref{eq:wS} reads $X^{tr\top}_Ur_U(\theta_U)=\theta_U\circ w_U(\theta)$. Differentiation of \eqref{eq:wS} with respect to $t^{tr}$ yields $M_U(\theta_U)\,\partial w_U/\partial t^{tr}=X^{tr\top}_U$. Hence $\Pi_U(\theta_U)$ is the derivative of $r_U(\theta_U)$ with respect to $t^{tr}$. Differentiation with respect to $\theta_j$ yields $M_U(\theta_U)\,\partial w_U/\partial\theta_j=-w_{U,j}(\theta)e_j$, i.e.
\begin{equation}\label{eq:dw}
\frac{\partial w_U}{\partial\theta_j}(\theta)=-w_{U,j}(\theta)\,M_U(\theta_U)^{-1}e_j,\qquad j\in U.
\end{equation}
For least squares, $r_U(\theta_U)=\Pi_U(\theta_U)t^{tr}$. If $t^{tr}$ varies, we write $f_S(\theta,t)$, $\hat w_S(\theta,t)$ and $r_U(\theta_U,t)$. For $\theta\ge0$, let $A(\theta)\eqdef\{S:|S|=\kappa,\ f_S(\theta)=V(\theta)\}$ be the set of \emph{active supports}. By Lemma~\ref{lem:persupport}, a vector $w$ is a global minimizer of (LL) if and only if $w=\hat w_S(\theta)$ for some $S\in A(\theta)$. For a support $S$ and $\theta\in\mathcal D$ let $\varphi_S(\theta)\eqdef L\big(\hat w_S(\theta)\big)$.

\begin{lemma}\label{lem:envelope}
Let $|S|\le\kappa$ and $\theta\in\mathcal D$. Then $\partial f_S/\partial\theta_i(\theta)=\tfrac12 w_{S,i}(\theta)^2$ for $i\in S$, and $\partial f_S/\partial\theta_i(\theta)=0$ for $i\notin S$. Hence $\nabla(f_S-f_T)(\theta)=\tfrac12\big(\hat w_S(\theta)\circ\hat w_S(\theta)-\hat w_T(\theta)\circ\hat w_T(\theta)\big)$ for any $S,T$. Its components equal $\tfrac12w_{S,j}(\theta)^2\ge0$ for $j\in S\setminus T$ and $-\tfrac12w_{T,j}(\theta)^2\le0$ for $j\in T\setminus S$, and they vanish for $j\notin S\cup T$. For $j\in S\cap T$, both signs are possible. In particular, $f_S$ is nondecreasing in each $\theta_i$ on $\R^n_{\ge0}$.
\end{lemma}

\begin{proposition}\label{thm:adjoint}
Let $S$ be a support. Then $\varphi_S$ is $C^\infty$ on $\mathcal D$ and depends only on $\theta_S$, and
\[
\partial_{\theta_i}\varphi_S(\theta) \;=\; w_{S,i}(\theta)\,\xi_{S,i}(\theta) \quad (i\in S), \qquad \partial_{\theta_i}\varphi_S(\theta)=0 \quad (i\notin S),
\]
where $\xi_S(\theta)\in\R^{|S|}$ solves $M_S(\theta_S)\,\xi_S(\theta) = -\nabla_wL\big(\hat w_S(\theta)\big)_S$.
\end{proposition}

\section{A Region-Decomposition Reformulation}\label{sec:reform}

\subsection{Value ties and discontinuity}\label{sec:whynot}

The upper-level objective is $\varphi_S(\theta)$ for some $S\in A(\theta)$. At a \emph{value tie}, i.e.\ if $|A(\theta)|\ge2$, the values $\varphi_S(\theta)$ may differ. Then the upper-level objective jumps.

\begin{example}\label{exm:tie}
Let $n=2$, $\kappa=1$, $X^{tr}=X^{val}=I_2$, $t^{tr}=(1,1)^\top$ and $t^{val}=(1,0)^\top$. Then $w_{\{i\}}(\theta)=1/(1+\theta_i)$ and $f_{\{i\}}(\theta)=1-\tfrac12/(1+\theta_i)$. Hence $f_{\{1\}}(\theta)<f_{\{2\}}(\theta)$ if and only if $\theta_1<\theta_2$. Thus the lower level selects the feature with the smaller penalty, and the tie set is $\{\theta_1=\theta_2\}$. At $\theta=(\vartheta,\vartheta)$, $\varphi_{\{1\}}(\theta)=\tfrac12\vartheta^2/(1+\vartheta)^2$, $\varphi_{\{2\}}(\theta)=\tfrac12+\tfrac12/(1+\vartheta)^2$ and $\varphi_{\{2\}}(\theta)-\varphi_{\{1\}}(\theta)=1/(1+\vartheta)$. Hence the upper-level objective jumps by $1/(1+\vartheta)$ across the tie line (Figure~\ref{S-fig:tie}).
\end{example}

\subsection{Regions}

For a support $S$ we define the \emph{region}
\[
R_S \;\eqdef\; \{\theta\ge0 \;:\; f_S(\theta)\le f_{S'}(\theta)\ \ \forall S',\ |S'|=\kappa\}=\{\theta\ge0:\ S\in A(\theta)\}.
\]
In discrete bilevel programming, such sets are called regions of stability \citep{fanghaeneldempe2009}. Each region is a closed subset of $\R^n_{\ge0}$, in general nonconvex. The union of all regions is $\R^n_{\ge0}$, since $A(\theta)\ne\emptyset$ for all $\theta\ge0$. For $S\ne S'$, $R_S\cap R_{S'}$ is contained in the tie set $\{f_S=f_{S'}\}$.

\begin{definition}\label{def:regions}
The \emph{optimistic region-decomposition reformulation} of (UL)--(LL) is
\[
\min_{S:\,|S|=\kappa}\ \ \inf_{\theta}\ \big\{\varphi_S(\theta) \;:\; \theta\in R_S\big\}.
\]
The \emph{optimistic upper-level objective} is $\varphi(\theta)\eqdef\min\{\varphi_S(\theta):S\in A(\theta)\}$, $\theta\ge0$.
\end{definition}

By the characterization of the global minimizers of (LL) in Section~\ref{sec:prelim}, Definition~\ref{def:regions} is the optimistic bilevel problem $\inf_{\theta\ge0}\varphi(\theta)$ \citep{dempe2002}. We denote its optimal value by $\mathrm{val}$. For fixed $S$, the inner problem $\min\{\varphi_S(\theta):\theta\in R_S\}$, the \emph{region problem} for $S$, is a nonlinear program with finitely many \emph{tie constraints} $f_S-f_{S'}\le0$ and the bounds $\theta\ge0$. It is smooth, since $f_S$, $f_{S'}$ and $\varphi_S$ are $C^\infty$ on $\mathcal D$ by Lemma~\ref{lem:persupport} and Proposition~\ref{thm:adjoint}.

\begin{proposition}\label{prop:locmin}
For $\theta^\ast\ge0$ let $A^\ast(\theta^\ast)\eqdef\{S\in A(\theta^\ast):\varphi_S(\theta^\ast)=\varphi(\theta^\ast)\}$.
\begin{enumerate}[label=(\alph*)]
\item Every $\bar\theta\ge0$ has a neighbourhood $\mathcal N$ with $A(\theta)\subseteq A(\bar\theta)$ for $\theta\in\mathcal N\cap\R^n_{\ge0}$. Consequently, $\varphi$ is lower semicontinuous on $\R^n_{\ge0}$, and $\varphi$ attains its infimum over every compact subset of $\R^n_{\ge0}$.
\item $\theta^\ast$ is a local minimizer of $\varphi$ on $\R^n_{\ge0}$ if and only if, for every $S\in A^\ast(\theta^\ast)$, $\theta^\ast$ is a local minimizer of $\min\{\varphi_S(\theta):\theta\in R_S\}$.
\end{enumerate}
\end{proposition}

\subsection{A formulation in the coefficients}\label{sec:collapse}

The optimal value does not depend on the form of the penalty. We show this for a general differentiable training loss $g:\R^n\to\R$ with partial derivatives $\partial_ig$. Let $p_i:\R\to\R$, $i=1,\dots,n$, be convex with $p_i(0)=0$ and $p_i(s)>0$ for $s\ne0$. For $\theta\in\R^n_{\ge0}$, let $W(\theta)$ be the set of global minimizers of
\begin{equation}\label{eq:llp}
\min_w\ g(w)+\sum_{i=1}^n\theta_ip_i(w_i)\quad\text{s.t.}\quad\|w\|_0\le\kappa .
\end{equation}
Ridge penalties correspond to $p_i(s)=\tfrac12s^2$ and weighted $\ell_1$ penalties to $p_i(s)=|s|$. Let
\[
F\eqdef\big\{w\in\R^n:\ \|w\|_0\le\kappa,\ \ w_i\,\partial_ig(w)\le0,\ i=1,\dots,n\big\}.
\]
For (LL), $-\partial_ig(w)=X_i^{tr\top}(t^{tr}-\nabla\psi(X^{tr}w))$. Then every nonzero coefficient of a vector in $F$ has the sign of the correlation of its feature with the training residual, unless this correlation vanishes.

\begin{theorem}\label{thm:coeff}
Let $L:\R^n\to\R$ be continuous, and let $g:\R^n\to\R$ be convex and differentiable. For every support $S$, let $g$ be strictly convex on the vectors supported in $S$ and attain its minimum over these vectors. Then the set $W(\theta)$ of global minimizers of \eqref{eq:llp} is nonempty and compact for every $\theta\ge0$, and the following holds.
\begin{enumerate}[label=(\alph*)]
\item We have $W(\theta)\subseteq F$ for every $\theta\ge0$.
\item For every $w\in F$, there are penalty vectors $\theta^\tau\in\R^n_{\ge0}$, indexed by $\tau>0$, such that $\theta^\tau_i=\tau$ if $w_i=0$, $\theta^\tau_i$ does not depend on $\tau$ if $w_i\ne0$, and $\max\{\|u-w\|:u\in W(\theta^\tau)\}\to0$ as $\tau\to\infty$.
\item The optimistic and the pessimistic optimal value coincide, and
\begin{equation}\label{eq:wspace}
\inf_{\theta\ge0}\,\min_{u\in W(\theta)}L(u)=\inf_{\theta\ge0}\,\max_{u\in W(\theta)}L(u)=\min_{w\in F}L(w).
\end{equation}
\item Let $w$ be a local minimizer of $L$ over $F$ with $\kappa$ nonzero entries. Then $\theta^\tau$ in (b) can be chosen such that, for all large $\tau$, $W(\theta^\tau)=\{w\}$, and $\theta^\tau$ is a local minimizer of $\theta\mapsto\min_{u\in W(\theta)}L(u)$ and of $\theta\mapsto\max_{u\in W(\theta)}L(u)$ on $\R^n_{\ge0}$.
\item Let $p_i(s)=|s|$ for all $i$. Then there is $B<\infty$ such that, for every $w\in F$, $W(\theta)=\{w\}$ for some $\theta\in[0,B]^n$. In particular, the infima in \eqref{eq:wspace} are attained.
\end{enumerate}
\end{theorem}

\begin{proof}
Since $g$ has a unique minimizer over the vectors supported in $S$, its sublevel sets are bounded there. Hence $W(\theta)$ is nonempty and compact.

(a) Let $w\in W(\theta)$ and $U\eqdef\mathrm{supp}\,w$. Then $w$ is a minimizer among all vectors supported in $U$. The optimality conditions give $-\partial_ig(w)=\theta_is_i$ with $s_i$ in the convex subdifferential $\partial p_i(w_i)$ for $i\in U$. By convexity and $p_i(0)=0$, $s_iw_i\ge p_i(w_i)>0$. Hence $w_i\,\partial_ig(w)=-\theta_is_iw_i\le0$ for $i\in U$. Since $w_i=0$ for $i\notin U$, $w\in F$.

(b) Let $w\in F$ and $U\eqdef\mathrm{supp}\,w$. For $i\in U$, choose a fixed $s_i\in\partial p_i(w_i)$ and set $\theta^\tau_i\eqdef-\partial_ig(w)/s_i$ for all $\tau>0$. Since $s_iw_i>0$ and $w\in F$, we have $\theta^\tau_i\ge0$. For $i\notin U$, set $\theta^\tau_i\eqdef\tau$. The objective of \eqref{eq:llp} is strictly convex on the vectors supported in $U$, and $w$ is its unique minimizer there. Let $f_w$ be its value, and let $\mu$ be the minimum of $g$ over all $u$ with $\|u\|_0\le\kappa$. Every $u\in W(\theta^\tau)$ has at most the value $f_w$. Hence $g(u)\le f_w$, so these $u$ are bounded, and $\tau\sum_{i\notin U}p_i(u_i)\le f_w-\mu$ gives $u_i\to0$ for $i\notin U$ as $\tau\to\infty$. Let $\bar u$ be an accumulation point of such $u$ for $\tau\to\infty$. Then $\bar u$ is supported in $U$ and has at most the value $f_w$. Hence $\bar u=w$, and the claim follows.

(c) The set $F$ contains $0$. It is closed, since the gradient of a differentiable convex function is continuous. For $w\in F$, convexity gives $g(0)\ge g(w)-\nabla g(w)^\top w\ge g(w)$. Hence $F$ is bounded, and the minimum over $F$ is attained. By (a), it is a lower bound for both infima. By (b) and the continuity of $L$, it is an upper bound for the pessimistic value.

(d) Let $w$ be a local minimizer of $L$ over $F$ with $\kappa$ nonzero entries. Choose $\varepsilon>0$ smaller than all $|w_i|$, $i\in\mathrm{supp}\,w$, and so small that $L(u)\ge L(w)$ for every $u\in F$ with $\|u-w\|<\varepsilon$. Let $\theta^\tau$ be as in the proof of (b). For every $\theta\ge0$, the set $W(\theta)$ is contained in the compact set of all $u$ with $\|u\|_0\le\kappa$ and $g(u)\le g(0)$. Since the objective of \eqref{eq:llp} is continuous in $(\theta,u)$, accumulation points of $u^k\in W(\theta^k)$ with $\theta^k\to\theta$ lie in $W(\theta)$. By (b), for every sufficiently large $\tau$, all $u\in W(\theta^\tau)$ satisfy $\|u-w\|<\varepsilon$. By the property of accumulation points above, this also holds for all $u\in W(\theta)$ with $\theta\ge0$ in a neighbourhood of $\theta^\tau$. For $i\in\mathrm{supp}\,w$, we have $|u_i-w_i|\le\|u-w\|<\varepsilon<|w_i|$, so $u_i\ne0$. Since $w$ has $\kappa$ nonzero entries and $\|u\|_0\le\kappa$, $u$ has the same support as $w$. By (a), $u\in F$, so the local-minimizer property gives $L(u)\ge L(w)$. For $\theta=\theta^\tau$, $u$ also minimizes the objective over the vectors supported in $\mathrm{supp}\,w$. By the proof of (b), $w$ is the only such minimizer. Hence $u=w$ and $W(\theta^\tau)=\{w\}$. Thus both $\theta\mapsto\min_{u\in W(\theta)}L(u)$ and $\theta\mapsto\max_{u\in W(\theta)}L(u)$ take values at least $L(w)$ near $\theta^\tau$, with equality at $\theta^\tau$.

(e) The set $F$ is compact by (c). Choose $B>|\partial_ig(u)|$ for all $u\in F$ and all $i$. Let $w\in F$ and $U\eqdef\mathrm{supp}\,w$. Set $\theta_i\eqdef|\partial_ig(w)|$ for $i\in U$ and $\theta_i\eqdef B$ for $i\notin U$. As in (b), $w$ is the unique minimizer among the vectors supported in $U$. Let $u\in W(\theta)$. Then $u\in F$ by (a). If $u_i\ne0$ for some $i\notin U$, then the optimality conditions give $|\partial_ig(u)|=B$, a contradiction. Hence $u$ is supported in $U$, and $u=w$.
\end{proof}

The function $g$ in (LL) satisfies the assumptions. For least squares, ridge penalties and $\kappa=n$, the sign conditions in $F$ already appear in \citep[Sect.~3]{chamberlain1976}. The proof does not use that $\kappa<n$. For $\kappa=n$, Theorem~\ref{thm:coeff} covers models without a cardinality constraint, for instance the elastic net with a fixed ridge term and one $\ell_1$ penalty per feature \citep{perezaros2026}. If only positive penalties are allowed, the infima in \eqref{eq:wspace} do not change, since $W(\theta)$ is close to $W(\theta^\tau)$ for $\theta$ near $\theta^\tau$. For binary labels, the logistic loss has the required properties if, on every support, the features are linearly independent and do not separate the two classes, even weakly. With an additional fixed ridge term, this always holds.

From now on, we consider (LL) again. Then $\mathrm{val}=\min_{w\in F}L(w)$. Next, we fix a support. By Proposition~\ref{thm:adjoint}, $\varphi_S$ depends only on $\theta_S$. We identify $x\in\R^\kappa$ with $\theta_S$ and regard $\varphi_S$ and $w_S$ as functions of $x$. The partial derivative with respect to $x_i$, $i\in S$, is denoted by $\partial_i$. We consider
\[
(P_S)\qquad \min_{x\in\R^\kappa_{\ge0}}\ \varphi_S(x),\qquad v(S)\eqdef\inf_{x\in\R^\kappa_{\ge0}}\varphi_S(x).
\]

\begin{corollary}\label{cor:collapse}
For every support $S$, $v(S)=\min\{L(w):w\in F,\ \mathrm{supp}\,w\subseteq S\}$. In particular, $\mathrm{val}=\min_{|S|=\kappa}v(S)$.
\end{corollary}

\begin{proof}
Apply Theorem~\ref{thm:coeff} to the features in $S$ only. Since $|S|=\kappa$, the cardinality constraint always holds, and $W(x)=\{w_S(x)\}$. The second claim follows since, for every $w\in F$, there is a support $S$ with $\mathrm{supp}\,w\subseteq S$.
\end{proof}

For a set $S$ with $|S|\le\kappa$ and $w\in\R^{|S|}$ let $c_S(w)\eqdef X^{tr\top}_S\big(t^{tr}-\nabla\psi(X^{tr}_Sw)\big)$. We also write $L(w)$ for the value of $L$ at $w$ extended by zero.

\begin{proposition}\label{prop:wspace}
Let $S$ be a support. The map $x\mapsto w_S(x)$ is a homeomorphism from $\{x\ge0:w_S(x)\text{ has no zero entry}\}$ onto $\{w\in\R^\kappa:w_i\ne0,\ w_ic_{S,i}(w)\ge0\ \forall i\in S\}$. Its inverse is $x_i=c_{S,i}(w)/w_i$.
\end{proposition}

\begin{lemma}\label{lem:priceout}
Let $S$ be a support and $\theta_S\ge0$ with $w_{S,i}(\theta_S)\ne0$ for all $i\in S$. Then there is $\bar\beta<\infty$ with the following property. Let $\theta\ge0$ coincide with $\theta_S$ on $S$ and satisfy $\theta_j\ge\bar\beta$ for all $j\notin S$. Then (LL) has the unique global minimizer $\hat w_S(\theta)$, $S$ is the unique minimizer of $S'\mapsto f_{S'}(\theta)$, the same holds near $\theta$, and $\varphi=\varphi_S$ near $\theta$. In particular, $\theta\in\operatorname{int}R_S$ relative to $\R^n_{\ge0}$.
\end{lemma}

If a minimizer of $L$ over $F$ has $\kappa$ nonzero entries, then $\varphi$ has a global minimizer by Proposition~\ref{prop:wspace} and Lemma~\ref{lem:priceout}. In general, the infimum of $\varphi$ need not be attained.

\begin{example}\label{exm:notattained}
Let $n=2$, $\kappa=1$, $X^{tr}=X^{val}=I_2$, $t^{tr}=(1,1)^\top$ and $t^{val}=(-1,-1)^\top$. Then $w=0$ minimizes $L$ over $F$, and $\mathrm{val}=1$. However, $\varphi_{\{i\}}(\theta)=\tfrac12\big((1+1/(1+\theta_i))^2+1\big)>1$, and this value tends to $1$ only for $\theta_i\to\infty$. Moreover, $\varphi$ decreases if both penalties are raised by the same amount, so it has no local minimizer. For $\ell_1$ penalties, this cannot happen by Theorem~\ref{thm:coeff}(e).
\end{example}

\section{Structural Properties}\label{sec:structure}

\subsection{Constraint qualifications and local minimizers}\label{sec:cq}

\begin{lemma}\label{lem:coincide}
Let $\theta\in R_S$ and let $T\ne S$, $|T|=\kappa$, satisfy $f_T(\theta)=f_S(\theta)$. Then the following statements are equivalent: (a) $w_T(\theta)$ vanishes on $T\setminus S$, (b) $\hat w_T(\theta)=\hat w_S(\theta)$, (c) $\nabla(f_S-f_T)(\theta)=0$. If $w_S(\theta)$ has \emph{full support}, i.e.\ $w_{S,i}(\theta)\ne0$ for all $i\in S$, then none of them holds.
\end{lemma}

\begin{theorem}\label{prop:cq}
Let $\theta^*\in R_S$. Then the Mangasarian--Fromovitz constraint qualification (MFCQ) holds at $\theta^*$ for $\min\{\varphi_S(\theta):\theta\in R_S\}$ if and only if $w_S(\theta^*)$ has full support.
\end{theorem}

\begin{proof}
The constraints are $h_T\eqdef f_S-f_T\le0$ ($T\ne S$) and $-\theta_i\le0$. Let $\mathcal T\eqdef A(\theta^*)\setminus\{S\}$ and $I_0\eqdef\{i:\theta^*_i=0\}$. First let $w_{S,i}(\theta^*)=0$ for some $i\in S$, and let $T\eqdef(S\setminus\{i\})\cup\{j\}$ with $j\notin S$. Then $\hat w_S$ is supported in $T$, so $f_T(\theta^*)\le f_S(\theta^*)=V(\theta^*)$. Hence $T\in\mathcal T$, and $\hat w_T=\hat w_S$ by uniqueness. By Lemma~\ref{lem:coincide}, $\nabla h_T(\theta^*)=0$, and MFCQ fails. Conversely, let MFCQ fail. Then the system of strict inequalities $\nabla h_T(\theta^*)^\top d<0$ for $T\in\mathcal T$ and $-e_i^\top d<0$ for $i\in I_0$ has no solution $d\in\R^n$. By Gordan's theorem of the alternative, applied to this system, some nonzero $(\lambda,\zeta)\ge0$ satisfies $\sum_{T\in\mathcal T}\lambda_T\nabla h_T(\theta^*)-\sum_{i\in I_0}\zeta_ie_i=0$. Put $\zeta_j\eqdef0$ for $j\notin I_0$. For $j\notin S$, Lemma~\ref{lem:envelope} turns the $j$-th component into $-\tfrac12\sum_{T\in\mathcal T,\,j\in T}\lambda_Tw_{T,j}^2-\zeta_j=0$. All terms have the same sign, so $\lambda_Tw_{T,j}=0$ for all $T\in\mathcal T$, $j\in T\setminus S$. If $\lambda=0$, then $\zeta=0$, a contradiction. Hence some $\lambda_T>0$, and $w_T$ vanishes on $T\setminus S$. By Lemma~\ref{lem:coincide}, $w_S(\theta^*)$ does not have full support.
\end{proof}

We say that \emph{support loss} occurs at $\theta$ if $w_S(\theta)$ has a zero entry. By Theorem~\ref{prop:cq}, MFCQ fails exactly at such points.

\begin{lemma}\label{lem:supportloss}
Let $\theta\in R_S$ with $U\eqdef\mathrm{supp}\,\hat w_S(\theta)\ne S$. Then $X^{tr\top}_{U^c}r_U(\theta_U)=0$.
\end{lemma}

\begin{lemma}\label{lem:rank}
Let $|U|\le\kappa$, $\theta\in\mathcal D$ and $I\eqdef\{i\in U:\theta_i=0\}$. Then $\ker\Pi_U(\theta_U)^\top=\operatorname{span}\{X^{tr}_i:i\in I\}$, and $\operatorname{rank}X^{tr\top}_Q\Pi_U(\theta_U)=\operatorname{rank}X^{tr}_{Q\cup I}-|I|$ for every $Q\subseteq U^c$.
\end{lemma}

\begin{theorem}\label{prop:genericfull}
Let $\kappa\le(n+1)/2$. Then, for almost every $t^{tr}$, $w_S(\theta)$ has full support for every support $S$ and every $\theta\in R_S$. Hence, for these $t^{tr}$, MFCQ holds at all feasible points of all region problems.
\end{theorem}

\begin{proof}
For $|U|\le\kappa-1$ let $\Phi_U(\theta_U)\eqdef X^{tr\top}_{U^c}\Pi_U(\theta_U)$. If support loss occurs at $\theta\in R_S$, then $X^{tr\top}_{U^c}r_U(\theta_U)=0$ with $U=\mathrm{supp}\,\hat w_S(\theta)$ by Lemma~\ref{lem:supportloss}. Fix $U$ and $I\subseteq U$, and consider all $\theta_U$ with $\theta_I=0$ and $\theta_{U\setminus I}>0$. By Lemma~\ref{lem:rank}, the derivative $\Phi_U(\theta_U)$ of $X^{tr\top}_{U^c}r_U(\theta_U,t)$ with respect to $t$ has the constant rank $r-|I|$ with $r\eqdef\operatorname{rank}X^{tr}_{U^c\cup I}$. Hence the zeros $(\theta_{U\setminus I},t)$ of this map lie in countably many manifolds of dimension $|U\setminus I|+m_{tr}-(r-|I|)=m_{tr}+|U|-r$. Assumption~\ref{ass:standing} gives $r\ge\min(n-|U|,\kappa)\ge|U|+1$, since $2|U|\le2\kappa-2\le n-1$. The dimension is therefore less than $m_{tr}$, and the projections onto the $t$-coordinates are null sets \citep[Ch.~1, Sect.~7]{guillemin1974}. There are finitely many pairs $(U,I)$. The last claim is Theorem~\ref{prop:cq}.
\end{proof}

For $\kappa>(n+1)/2$, support loss can occur for generic data. Example~\ref{S-exm:supportloss} gives an instance with $n=4$ and $\kappa=3$ at which MFCQ fails. At points without support loss, the region problem reduces to $(P_S)$.

\begin{proposition}\label{prop:reduction}
Let $\theta^\ast\in R_S$, and let $w_S(\theta^\ast)$ have full support.
\begin{enumerate}[label=(\alph*)]
\item $\theta^\ast$ is a local minimizer of $\min\{\varphi_S(\theta):\theta\in R_S\}$ if and only if $\theta^\ast_S$ is a local minimizer of $(P_S)$.
\item $\theta^\ast$ is a KKT point of $\min\{\varphi_S(\theta):\theta\in R_S\}$ if and only if $\theta^\ast_S$ is a KKT point of $(P_S)$. The multipliers are unique, and all tie multipliers vanish.
\end{enumerate}
\end{proposition}

If $w_S(\theta^\ast)$ has a zero entry, then a local minimizer $\theta^\ast$ of the region problem need not be a KKT point. Example~\ref{S-exm:cqfail} gives an instance with $n=3$ and $\kappa=2$. Such data are nongeneric (Theorem~\ref{prop:genericfull}).

The next theorem holds for all validation data. In Theorem~\ref{thm:localmin}, we show MFCQ at all local minimizers of $\varphi$ for generic validation data.

\begin{theorem}\label{thm:kktgeneric}
Let $\kappa\le(n+1)/2$, or let Assumption~\ref{ass:genpos} hold. For almost every $t^{tr}$, the following holds for all validation data and every support $S$. If $\theta^\ast$ is a local minimizer of $\min\{\varphi_S(\theta):\theta\in R_S\}$, then $\theta^\ast_S$ is a KKT point of $(P_S)$, and $\theta^\ast$ is a KKT point of the region problem with vanishing tie multipliers. In particular, this holds at every local minimizer $\theta^\ast$ of $\varphi$ for every $S\in A^\ast(\theta^\ast)$.
\end{theorem}

\begin{proof}
The last claim follows from Proposition~\ref{prop:locmin}(b). If $w_S(\theta^\ast)$ has full support, the first claim follows from Proposition~\ref{prop:reduction}. For $\kappa\le(n+1)/2$, this is always the case by Theorem~\ref{prop:genericfull}. Now let Assumption~\ref{ass:genpos} hold. It remains to consider the case that $w_S(\theta^\ast)$ has a zero entry. Then MFCQ fails by Theorem~\ref{prop:cq}, so we cannot use it to derive the KKT conditions. Instead, we construct directions along which $S$ remains optimal. We first show that a certain derivative generically has full row rank. Supports with the same solution have the same value and gradient at $\theta^\ast$, so we then compare their values up to second order. This yields an open cone of directions, which suffices for the KKT conditions. The details are given in Sect.~\ref{S-sec:sproofs}.
\end{proof}

\begin{lemma}\label{lem:signs}
Let $S$ be a support.
\begin{enumerate}[label=(\alph*)]
\item If $x,x'\ge0$ and $w_S(x)$ and $w_S(x')$ have no zero entry, then the signs of $w_S(x)$ are not opposite to those of $w_S(x')$ in all entries.
\item Let $\psi$ be quadratic, and let $L$ be strictly convex on the vectors supported in $S$. For every $\sigma\in\{-1,1\}^\kappa$, there is at most one local minimizer $x$ of $(P_S)$ such that $w_S(x)$ has the signs $\sigma$. In particular, $(P_S)$ has at most $2^{\kappa-1}$ local minimizers $x$ for which $w_S(x)$ has no zero entry.
\end{enumerate}
\end{lemma}

For positive penalties and least squares, (a) is \citep[Theorem~3]{leamer2016}, and the bound $2^{\kappa-1}$ on the number of sign patterns is a corollary there. The proof of (b) uses that $c_S$ is affine. Hence it does not extend to the logistic loss.

For a support $S$ and $I\subseteq S$ let $H_{S,I}\eqdef\{w\in\R^\kappa:c_{S,i}(w)=0\ \forall i\in I\}$, with $H_{S,\emptyset}\eqdef\R^\kappa$. Since the derivative $-G_S(w)$ of $c_S$ with $G_S(w)\eqdef X^{tr\top}_S\nabla^2\psi(X^{tr}_Sw)X^{tr}_S$ is nonsingular, $H_{S,I}$ is empty or a manifold of dimension $\kappa-|I|$. A vector $w$ is a critical point of $L$ on $H_{S,I}$ if and only if, for some $\zeta\in\R^{|I|}$,
\begin{equation}\label{eq:crit}
\nabla_wL(w)_S+\sum_{i\in I}\zeta_iG_S(w)e_i=0,\qquad c_{S,i}(w)=0,\ i\in I.
\end{equation}

\begin{lemma}\label{lem:generic}
Let Assumption~\ref{ass:kruskal}(b) hold. For almost every $t^{tr}$ and, for each such $t^{tr}$, almost every $t^{val}$, the following holds for all supports $S,S'$ and all $I\subseteq S$, $I'\subseteq S'$.
\begin{enumerate}[label=(\alph*)]
\item All critical points of $L$ on $H_{S,I}$ are nondegenerate and have no zero entry.
\item If $w$ is a critical point of $L$ on $H_{S,I}$, then $c_{S,i}(w)\ne0$ for all $i\in S\setminus I$.
\item If critical points of $L$ on $H_{S,I}$ and $H_{S',I'}$ have the same value of $L$, then they coincide after extension by zero.
\item Let $S=D\cup U$ with disjoint sets $D\ne\emptyset$ and $U\supseteq I$. Then the derivative of $x_{U\setminus I}\mapsto X^{tr\top}_Dr_U(x_U)$ with $x_I=0$ has full row rank at every zero of this map with $x_{U\setminus I}>0$.
\end{enumerate}
\end{lemma}

We now describe the local minimizers of $\varphi$.

\begin{theorem}\label{thm:localmin}
Let $\kappa\le(n+1)/2$, or let Assumption~\ref{ass:genpos} hold. Let Assumption~\ref{ass:kruskal}(b) hold. For almost every $t^{tr}$ and, for each such $t^{tr}$, almost every $t^{val}$, the following holds.
\begin{enumerate}[label=(\alph*)]
\item Let $x$ be a local minimizer of $(P_S)$ for some support $S$, and let $I\eqdef\{i\in S:x_i=0\}$. Then $w_S(x)$ is a critical point of $L$ on $H_{S,I}$ and has no zero entry. Moreover, $\partial_i\varphi_S(x)>0$ for $i\in I$, and the Hessian of $\varphi_S$ at $x$ with respect to the coordinates in $S\setminus I$ is positive definite. In particular, $(P_S)$ has only finitely many local minimizers.
\item A point $\theta^\ast\ge0$ is a local minimizer of $\varphi$ if and only if $A^\ast(\theta^\ast)=\{S\}$ for a single support $S$ and $\theta^\ast_S$ is a local minimizer of $(P_S)$. In this case, MFCQ holds at $\theta^\ast$ for the region problem of $S$.
\item Let $S$ and $x$ be as in (a). Then every $\theta\ge0$ with $\theta_S=x$ and $\theta_j\ge\bar\beta$ for $j\notin S$, with $\bar\beta$ from Lemma~\ref{lem:priceout}, is a local minimizer of $\varphi$ with $\varphi(\theta)=\varphi_S(x)$.
\end{enumerate}
\end{theorem}

\begin{proof}
Let $t^{tr}$ and $t^{val}$ be such that the conclusions of Theorem~\ref{thm:kktgeneric} and Lemma~\ref{lem:generic} hold. We first prove a claim that is used in (a) and (b). Let $S$ be a support, $x\ge0$, $D\eqdef\{i\in S:w_{S,i}(x)=0\}$, $U\eqdef S\setminus D$ and $I\eqdef\{i\in U:x_i=0\}$. Suppose that
\begin{equation}\label{eq:flat}
\partial_j\varphi_S(x_U,x'_D)=0\quad\text{for all }j\in U\setminus I\text{ and all }x'_D\ge x_D\text{ close to }x_D.
\end{equation}
We claim that $D=\emptyset$ and that $w_S(x)$ is a critical point of $L$ on $H_{S,I}$. By Proposition~\ref{thm:adjoint}, $\partial_i\varphi_S=w_{S,i}\xi_{S,i}$. For $j\in U\setminus I$, we have $w_{S,j}(x)\ne0$, so \eqref{eq:flat} gives $\xi_{S,j}(x)=0$. Let $i\in D$ and $j\in U\setminus I$. By \eqref{eq:flat}, the one-sided derivative of $\partial_j\varphi_S$ with respect to $x_i$ vanishes at $x$. Since $\varphi_S$ is $C^\infty$ and $w_{S,i}(x)=0$, we obtain $0=\partial_j\partial_i\varphi_S(x)=\xi_{S,i}(x)\,\partial_jw_{S,i}(x)$. We show that $\partial_jw_{S,i}(x)\ne0$ for some $j\in U\setminus I$. Since $w_{S,D}(x)=0$, we have $\hat w_S(x)=\hat w_U(x)$, and \eqref{eq:wS} gives $X^{tr\top}_Dr_U(x_U)=0$. By \eqref{eq:dw}, $M_S(x)\,\partial_jw_S(x)=-w_{S,j}(x)e_j$ for $j\in U$. Elimination of the components in $U$ yields $N_D\,\partial_jw_{S,D}(x)=X^{tr\top}_D\partial_jr_U(x_U)$, where $N_D$ is the Schur complement of $M_U(x_U)$ in $M_S(x)$. By Lemma~\ref{lem:generic}(d), the vectors on the right-hand side with $j\in U\setminus I$ span $\R^D$. Since $N_D$ is nonsingular, the vectors $\partial_jw_{S,D}(x)$, $j\in U\setminus I$, also span $\R^D$. Hence their $i$-th components are not all zero, and $\xi_{S,i}(x)=0$. Thus $\xi_S(x)$ vanishes outside $I$. For $i\in I$, $x_i=0$ and $M_S(x)e_i=G_S(w_S(x))e_i$. The definition of $\xi_S$ therefore gives $\nabla_wL(\hat w_S(x))_S=-M_S(x)\xi_S(x)=-\sum_{i\in I}\xi_{S,i}(x)G_S(w_S(x))e_i$. Moreover, $c_{S,i}(w_S(x))=x_iw_{S,i}(x)=0$ for $i\in I$. Hence \eqref{eq:crit} holds with $\zeta_i=\xi_{S,i}(x)$, and $w_S(x)$ is a critical point. By Lemma~\ref{lem:generic}(a), it has no zero entry, i.e.\ $D=\emptyset$.

(a) Let $D$ and $U$ be as above. Since $w_{S,D}(x)=0$, $w_S(x)$ also solves \eqref{eq:wS} if $x_D$ is replaced by any $x'_D\ge0$. Hence $w_S$ and $\varphi_S$ do not change. If $x'_D$ is close to $x_D$, then $(x_U,x'_D)$ is therefore a local minimizer as well. Its components in $U\setminus I$ are positive, so \eqref{eq:flat} holds. By the claim, $w_S(x)$ is a critical point of $L$ on $H_{S,I}$ and has no zero entry. For $i\in I$, $\partial_i\varphi_S(x)=w_{S,i}\xi_{S,i}\ge0$, since $x$ is a local minimizer. If $\xi_{S,i}(x)=0$, then $w_S(x)$ is also a critical point of $L$ on $H_{S,I\setminus\{i\}}$, and $c_{S,i}(w_S(x))=0$ contradicts Lemma~\ref{lem:generic}(b). By \eqref{eq:dw}, the derivatives $\partial_jw_S(x)$, $j\in S\setminus I$, are linearly independent. Their number is the dimension of $H_{S,I}$. Hence $w_S$ maps a neighbourhood of $x$ in the face $\{x_I=0\}$ diffeomorphically onto a neighbourhood of $w_S(x)$ in $H_{S,I}$. By Lemma~\ref{lem:generic}(a), the Hessian of $\varphi_S=L\circ w_S$ at $x$ in the coordinates $S\setminus I$ is nonsingular. It is positive semidefinite, since $x$ is a local minimizer, and therefore positive definite. Finally, the critical points of $L$ on $H_{S,I}$ in the compact set $F$ are isolated and form a closed set. Hence there are only finitely many, and $w_S(x)$ determines $x$ by Proposition~\ref{prop:wspace}.

(b) Let $\theta^\ast$ be a local minimizer of $\varphi$ and $S\in A^\ast(\theta^\ast)$. By Proposition~\ref{prop:locmin}(b), $\theta^\ast$ is a local minimizer of the region problem for $S$. Let $D\eqdef\{i\in S:w_{S,i}(\theta^\ast)=0\}$. If the penalties $\theta^\ast_i$, $i\in D$, are raised slightly, then $f_S$ and $\varphi_S$ do not change, and no $f_T$ decreases. The new point is therefore in $R_S$ and a local minimizer of the region problem as well. By Theorem~\ref{thm:kktgeneric}, its components in $S$ form a KKT point of $(P_S)$. Hence \eqref{eq:flat} holds at $x=\theta^\ast_S$. By the claim, $D=\emptyset$, and Proposition~\ref{prop:reduction}(a) shows that $\theta^\ast_S$ is a local minimizer of $(P_S)$. By (a), $w_S(\theta^\ast)$ is a critical point without zero entries and with the value $\varphi(\theta^\ast)$. For two different supports, such points do not coincide after extension by zero. By Lemma~\ref{lem:generic}(c), $A^\ast(\theta^\ast)=\{S\}$. The converse follows from Proposition~\ref{prop:locmin}(b), since $\varphi_S$ depends only on $\theta_S$. MFCQ holds by (a) and Theorem~\ref{prop:cq}.

(c) By (a), $w_S(x)$ has no zero entry. By Lemma~\ref{lem:priceout}, $S$ is the only active support near $\theta$, and (b) gives the assertion.
\end{proof}

By Lemma~\ref{lem:signs}(b), $(P_S)$ has at most $2^{\kappa-1}$ local minimizers for the squared losses. It may have none (Example~\ref{exm:notattained}), and for $\kappa=2$ the bound is attained (Example~\ref{S-exm:twomin}). By Lemma~\ref{lem:generic}(c), all global minimizers of $\varphi$ share the same support $S$ and the same penalties on $S$. Local minimizers of $\varphi$ are never isolated, since the penalties outside $S$ can be raised.

The local minimizers in Theorem~\ref{thm:localmin} are not specific to ridge penalties. By Proposition~\ref{prop:wspace}, the vector $w_S(x)$ in (a), extended by zero, is a local minimizer of $L$ over $F$. By Theorem~\ref{thm:coeff}(d), it yields a local minimizer of the bilevel problem for all penalties $p_i$ considered there. The converse does not hold. For $\ell_1$ penalties, $W(\theta)=\{0\}$ if all $\theta_i$ are large, and all these $\theta$ are local minimizers.

The next example shows that every support can contribute local minimizers of $\varphi$, in general with different values. A method that only finds a local minimizer can therefore end at a poor support.

\begin{example}\label{exm:many}
Let $X^{tr}=X^{val}=I_n$, $t^{tr}=2\cdot\mathbf1$ and $0<t^{val}_i<2$ for all $i$. Then $w_{S,i}(x)=2/(1+x_i)$ and $\varphi_S(x)=\tfrac12\sum_{i\in S}\big(t^{val}_i-2/(1+x_i)\big)^2+\tfrac12\sum_{j\notin S}(t^{val}_j)^2$. For every support $S$, $(P_S)$ has the unique local minimizer $x_i=2/t^{val}_i-1$, $i\in S$, with value $v(S)=\tfrac12\sum_{j\notin S}(t^{val}_j)^2$. By Lemma~\ref{lem:priceout}, $\varphi$ has local minimizers with the value $v(S)$ for each of the $\binom n\kappa$ supports $S$. The value $v(S)$ depends on $S$. It is smallest if $S$ consists of the indices of $\kappa$ largest entries of $t^{val}$. These minimizers are nondegenerate. Hence every support contributes local minimizers also for all data close to the given ones.
\end{example}

\begin{remark}\label{rem:losses}
Most results of this section are not restricted to ridge penalties and to the validation loss $L$ in (UL). Propositions~\ref{prop:locmin} and~\ref{prop:reduction} and Theorems~\ref{prop:cq}, \ref{prop:genericfull} and~\ref{thm:kktgeneric} hold for every continuously differentiable $L$, since their proofs use only the gradient formula in Proposition~\ref{thm:adjoint}. In Theorems~\ref{thm:kktgeneric} and~\ref{thm:localmin}, the terms $\tfrac12w_i^2$ in (LL) can be replaced by $C^\infty$ functions $p_i(w_i)$ with $p_i(0)=p_i'(0)=0$ and $p_i''>0$. In the proofs, one replaces $\tfrac12w_{S,i}^2$ by $p_i(w_{S,i})$ in Lemma~\ref{lem:envelope}, $w_{U,j}$ by $p_j'(w_{U,j})$ in \eqref{eq:dw}, $\theta_i$ by $\theta_ip_i''(w_i)$ in $M_S$, and $c_{S,i}(w)/w_i$ by $c_{S,i}(w)/p_i'(w_i)$ in Proposition~\ref{prop:wspace}.

The genericity results do not apply directly to binary labels and counts. Binary labels do not lie in $\mathcal T_\psi=(0,1)^{m_{tr}}$ for logistic regression. Positive counts lie in $\mathcal T_\psi=(0,\infty)^{m_{tr}}$, but count vectors form a subset of Lebesgue measure zero. Zero counts lie on the boundary. Validation binary labels or counts are allowed, but they are not generic. The genericity statements hold almost surely when the training targets are randomly perturbed by a distribution with a density and remain in $\mathcal T_\psi$. In particular, the counts that are zero must be perturbed to positive values. Fixed smoothing constants or fixed perturbations do not create genericity.
\end{remark}

\subsection{Structure of tie sets}\label{sec:ties}

In Example~\ref{exm:tie}, the tie set is a hypersurface, and $\varphi$ jumps across it. This is typical for generic data.

\begin{proposition}\label{thm:tiestructure}
Let $S\ne S'$ be supports, $C\eqdef S\cap S'$ and $\theta\ge0$. Then $\nabla(f_S-f_{S'})(\theta)=0$ if and only if $\hat w_S(\theta)=\hat w_{S'}(\theta)$, if and only if $X_k^{tr\top}r_C(\theta_C)=0$ for all $k\in S\div S'$. In this case, $\hat w_S(\theta)=\hat w_{S'}(\theta)=\hat w_C(\theta)$, $f_S(\theta)=f_{S'}(\theta)$ and $\varphi_S(\theta)=\varphi_{S'}(\theta)$.
\end{proposition}

Let $\theta\in(0,\infty)^n$ with $A(\theta)=\{S,S'\}$, $\hat w_S(\theta)\ne\hat w_{S'}(\theta)$ and $\varphi_S(\theta)\ne\varphi_{S'}(\theta)$. Then $S$ and $S'$ are uniquely optimal on the two sides of $\{f_S=f_{S'}\}$ near $\theta$, and $\varphi$ is discontinuous at $\theta$. By Theorem~\ref{thm:restricted} with $p=n$ and under Assumption~\ref{ass:kruskal}, for almost all data, all other ties in $(0,\infty)^n$ lie in a finite union of submanifolds of dimension at most $n-2$.

\section{Restricted Penalty Classes}\label{sec:restricted}

\subsection{Shared penalties}\label{sec:shared}

In applications, features often share a penalty. Let $G_1,\dots,G_p$ be a partition of $\{1,\dots,n\}$ into nonempty groups, and let $E\in\{0,1\}^{n\times p}$ with $E_{i\ell}=1$ if and only if $i\in G_\ell$. The \emph{group class} consists of the penalties $\theta=E\eta$, $\eta\in\R^p_{\ge0}$. For $p=1$ this is the \emph{scalar class} $\theta=\gamma\mathbf1$, and for $p=n$, $G_i=\{i\}$, the feature-wise class of the previous sections. We write $\varphi^E(\eta)\eqdef\varphi(E\eta)$, $R^E_S\eqdef\{\eta\ge0:E\eta\in R_S\}$ and $\mathrm{val}^E\eqdef\inf_{\eta\ge0}\varphi^E(\eta)$.

\begin{proposition}\label{prop:restricted}
\begin{enumerate}[label=(\alph*)]
\item $\varphi^E$ is lower semicontinuous on $\R^p_{\ge0}$, and $\eta^\ast$ is a local minimizer of $\varphi^E$ if and only if, for every $S\in A^\ast(E\eta^\ast)$, $\eta^\ast$ is a local minimizer of $\min\{\varphi_S(E\eta):\eta\in R^E_S\}$.
\item $\mathrm{val}\le\mathrm{val}^E$.
\end{enumerate}
\end{proposition}

With one penalty per feature, the optimal value does not depend on the form of the penalty by Theorem~\ref{thm:coeff}. The next example shows that this is not true for shared penalties, and that the inequality in Proposition~\ref{prop:restricted}(b) can be strict.

\begin{example}\label{exm:gap}
Let $n=3$, $\kappa=2$, $X^{tr}=X^{val}=I_3$, $t^{tr}=(1,2,0)^\top$, $t^{val}=(0,1,0)^\top$, and consider the scalar class. Then $\{1,2\}$ is the unique lower-level optimum for every $\gamma\ge0$, and $\hat w_{\{1,2\}}(\gamma\mathbf1)=(1,2,0)^\top/(1+\gamma)$. Hence $\mathrm{val}^E=\min_{0\le s\le1}\tfrac12(s^2+(1-2s)^2)=\tfrac1{10}$. For the $\ell_1$ penalty $\gamma\|w\|_1$ with $\gamma=1$, the lower-level solution is $(0,1,0)^\top$, and the optimal value is $0$. With one penalty per feature, both values are $0$, since $(0,1,0)^\top\in F$.
\end{example}

In the scalar class, minimizing $\varphi^E$ over a finite grid is hold-out best-subset selection (HO-BS) with a tuned ridge weight. If both the support and $\gamma$ are chosen on validation data (VS), the value is $\min_S\inf_{\gamma\ge0}\varphi_S(\gamma\mathbf1)$. It lies between $\mathrm{val}$ and $\mathrm{val}^E$.

For ties, we use the open neighbourhood $\mathcal D^E\eqdef\{\eta\in\R^p:E\eta\in\mathcal D\}$ of $\R^p_{\ge0}$. The next lemma shows that ties between supports with different solutions can be removed by small changes of the training target.

\begin{lemma}\label{lem:tgrad}
Let Assumption~\ref{ass:kruskal}(a) hold, and let $S,T,T'$ be distinct supports. Let $(\theta,t)$ be a point at which $\hat w_S$, $\hat w_T$ and $\hat w_{T'}$ are defined by Lemma~\ref{lem:persupport}. This includes all $\theta\ge0$ and $t\in\mathcal T_\psi$.
\begin{enumerate}[label=(\alph*)]
\item If $\hat w_S(\theta,t)\ne\hat w_T(\theta,t)$, then $\nabla_t(f_S-f_T)(\theta,t)\ne0$.
\item Let $\theta\ge0$ and $t\in\mathcal T_\psi$. If $f_S(\theta,t)=f_T(\theta,t)=f_{T'}(\theta,t)$ and the vectors $\hat w_S(\theta,t)$, $\hat w_T(\theta,t)$ and $\hat w_{T'}(\theta,t)$ are pairwise different, then $\nabla_t(f_S-f_T)(\theta,t)$ and $\nabla_t(f_S-f_{T'})(\theta,t)$ are linearly independent.
\end{enumerate}
\end{lemma}

\begin{theorem}\label{thm:restricted}
Let Assumption~\ref{ass:kruskal}(a) hold. For almost every $t^{tr}$, the following holds for all supports $S\ne S'$.
\begin{enumerate}[label=(\alph*)]
\item The set $\{\eta\in\R^p_{\ge0}:\hat w_S(E\eta)=\hat w_{S'}(E\eta)\}$ is contained in an embedded submanifold of dimension $p-2|S\setminus S'|$.
\item Let $Z^E_{SS'}$ be the set of all $\eta\in\mathcal D^E$ with $f_S(E\eta)=f_{S'}(E\eta)$ and $\hat w_S(E\eta)\ne\hat w_{S'}(E\eta)$. At every $\eta\in Z^E_{SS'}$, the gradient of $\eta\mapsto f_S(E\eta)-f_{S'}(E\eta)$ is nonzero. Hence $Z^E_{SS'}$ is empty or a hypersurface.
\item The set $\{\eta\in\R^p_{\ge0}:|A(E\eta)|\ge3\}$ is contained in a finite union of embedded submanifolds of dimension at most $p-2$.
\item If, in addition, Assumption~\ref{ass:kruskal}(b) holds, then, for almost every $t^{val}$, the set $\{\eta\in Z^E_{SS'}:\varphi_S(E\eta)=\varphi_{S'}(E\eta)\}$ is empty or an embedded submanifold of dimension $p-2$.
\end{enumerate}
If a dimension in (a), (c) or (d) is negative, then the corresponding set is empty.
\end{theorem}

\begin{proof}
We use the parametric transversality theorem \citep[Ch.~2, Sect.~3]{guillemin1974} also on open sets of pairs $(\eta,t)$. Its proof still applies, since it uses Sard's theorem for the projection of the zero set onto the $t$-coordinates.

(a) By Proposition~\ref{thm:tiestructure}, the set is contained in the zero set of $\eta\mapsto X^{tr\top}_{S\div S'}r_C((E\eta)_C)$ with $C=S\cap S'$. By Lemma~\ref{lem:rank} and Assumption~\ref{ass:kruskal}(a), the derivative of this map with respect to $t^{tr}$ has the full row rank $2|S\setminus S'|$. The claim follows from the parametric transversality theorem.

(b) By Lemma~\ref{lem:tgrad}(a), the gradient of $(\eta,t)\mapsto(f_S-f_{S'})(E\eta,t)$ is nonzero at each zero of this function with $\hat w_S\ne\hat w_{S'}$. Hence, for almost every $t^{tr}$, zero is a regular value of $\eta\mapsto(f_S-f_{S'})(E\eta)$ on the set of all $\eta$ with $\hat w_S(E\eta)\ne\hat w_{S'}(E\eta)$.

(c) Let $S,T,T'$ be distinct supports. By (a), the points $\eta\ge0$ at which two of the solutions $\hat w_S,\hat w_T,\hat w_{T'}$ coincide lie in submanifolds of dimension at most $p-2$. By Lemma~\ref{lem:tgrad}(b), the derivative of $(f_S-f_T,f_S-f_{T'})$ with respect to $t$ has full row rank near each zero of this map with $\eta\ge0$ and pairwise different solutions. Hence, for almost every $t^{tr}$, these zeros lie in a submanifold of dimension $p-2$. There are finitely many triples.

(d) For $\eta\in Z^E_{SS'}$, the gradient of $\varphi_S-\varphi_{S'}$ with respect to $t^{val}$ is $X^{val}(\hat w_{S'}-\hat w_S)\ne0$. Together with (b), the derivative of $(f_S-f_{S'},\varphi_S-\varphi_{S'})$ with respect to $(\eta,t^{val})$ has full row rank at each zero of this map. The claim follows as before.
\end{proof}

For $p=1$, Theorem~\ref{thm:restricted} says that, for almost every $t^{tr}$, no two tied supports have the same lower-level solution and no three supports tie. Similarly, the lower level of a bilevel problem with $C^3$ data and one upper-level variable generically has at most two global solutions \citep[Theorem~4.1]{jongenshikhman2012}. Under Assumption~\ref{ass:kruskal}(b), for almost all data, $\varphi^E$ jumps wherever the optimal support changes in $(0,\infty)$.

For the KKT conditions, we need the following generic properties of ties. They also cover $\eta$ with zero components.

\begin{lemma}\label{lem:generictie}
Let Assumption~\ref{ass:kruskal}(a) hold, and let $p\le n-\kappa$ or $\kappa\le(n+1)/2$. For almost every $t^{tr}$, the following holds for all $\eta\ge0$ and all $S,T\in A(E\eta)$ with $S\ne T$, where $\mathcal G\eqdef\{\ell:\eta_\ell>0\}$.
\begin{enumerate}[label=(\alph*)]
\item $\hat w_S(E\eta)\ne\hat w_T(E\eta)$.
\item The gradient of $\eta\mapsto f_S(E\eta)-f_T(E\eta)$ with respect to $\eta_{\mathcal G}$ is nonzero.
\item If $T'\in A(E\eta)\setminus\{S,T\}$, then the gradients of $\eta\mapsto f_S(E\eta)-f_T(E\eta)$ and $\eta\mapsto f_S(E\eta)-f_{T'}(E\eta)$ with respect to $\eta_{\mathcal G}$ are linearly independent. In particular, $|\mathcal G|\ge2$ if $|A(E\eta)|\ge3$.
\end{enumerate}
\end{lemma}

\begin{theorem}\label{thm:scalarkkt}
Let Assumption~\ref{ass:kruskal}(a) hold, and let $p\le n-\kappa$ or $\kappa\le(n+1)/2$. For almost every $t^{tr}$, the following holds for all validation data. Let $\eta^\ast$ be a local minimizer of $\varphi^E$ and $S\in A^\ast(E\eta^\ast)$.
\begin{enumerate}[label=(\alph*)]
\item If $|A(E\eta^\ast)|\le3$, then the linear independence constraint qualification (LICQ) holds at $\eta^\ast$ for $\min\{\varphi_S(E\eta):\eta\in R^E_S\}$, and $\eta^\ast$ is a KKT point of this problem with unique multipliers.
\item If $p\le2$, then $\eta^\ast$ is a KKT point of this problem. For $p=1$, we always have $|A(E\eta^\ast)|\le2$.
\end{enumerate}
\end{theorem}

\begin{proof}
Let $t^{tr}$ be such that the conclusions of Lemma~\ref{lem:generictie} hold. By Proposition~\ref{prop:restricted}(a), $\eta^\ast$ is a local minimizer of $\min\{\varphi_S(E\eta):\eta\in R^E_S\}$. The constraints of this problem are $h_T(\eta)\eqdef f_S(E\eta)-f_T(E\eta)\le0$ for $T\ne S$ and $-\eta_\ell\le0$. Let $\mathcal G\eqdef\{\ell:\eta^\ast_\ell>0\}$ and $\mathcal T\eqdef A(E\eta^\ast)\setminus\{S\}$. The active constraints at $\eta^\ast$ are those with $T\in\mathcal T$ and $\ell\notin\mathcal G$. Let $a_T\eqdef\nabla h_T(\eta^\ast)\in\R^p$ for $T\in\mathcal T$.

(a) We have $|\mathcal T|\le2$. By Lemma~\ref{lem:generictie}(b) and~(c), the vectors $a_T$, $T\in\mathcal T$, restricted to $\mathcal G$ are linearly independent. The gradients $-e_\ell$, $\ell\notin\mathcal G$, of the active bounds vanish on $\mathcal G$. Hence all active gradients are linearly independent, i.e.\ LICQ holds. Therefore $\eta^\ast$ is a KKT point with unique multipliers.

(b) If $|\mathcal G|\le1$, then $|A(E\eta^\ast)|\le2$ by Lemma~\ref{lem:generictie}(c), and the assertion follows from (a). This covers the case $p=1$. Now let $p=|\mathcal G|=2$. Then no bound is active. By Lemma~\ref{lem:generictie}(b) and~(c), the vectors $a_T\in\R^2$, $T\in\mathcal T$, are nonzero and pairwise linearly independent. Let $\mathcal K\eqdef\{\delta\in\R^2:a_T^\top\delta\le0\ \forall T\in\mathcal T\}$.

First let $\mathcal K=\{0\}$. The tangent cone of $R^E_S$ at $\eta^\ast$ is contained in $\mathcal K$ and hence equal to $\{0\}$. Thus the Abadie constraint qualification holds. Now let $0\ne\delta\in\mathcal K$. All vectors in $\R^2$ that are orthogonal to $\delta$ are multiples of each other. Hence $a_T^\top\delta=0$ for at most one $T\in\mathcal T$. If there is no such $T$, then $\delta$ satisfies all inequalities strictly. Otherwise, consider $\delta-\varepsilon a_T$ for this $T$ and small $\varepsilon>0$. We have $a_T^\top(\delta-\varepsilon a_T)=-\varepsilon\|a_T\|^2<0$, and the other inequalities remain strict. Hence MFCQ holds. In both cases, the local minimizer $\eta^\ast$ is a KKT point.
\end{proof}

In contrast to Theorem~\ref{thm:kktgeneric}, the tie multipliers need not vanish, and region boundaries can create local minimizers. The next example shows this for a single penalty.

\begin{example}\label{exm:jump}
In the scalar class, let $n=2$, $\kappa=1$, $X^{tr}=\operatorname{diag}(1,7)$, $t^{tr}=(1,\tfrac57)^\top$, $X^{val}=I_2$ and $t^{val}=(0,-2)^\top$. Then $w_{\{1\}}(\gamma\mathbf1)=1/(1+\gamma)$ and $w_{\{2\}}(\gamma\mathbf1)=5/(49+\gamma)$. The support $\{1\}$ is optimal if and only if $\gamma\le1$, and $\{2\}$ if and only if $\gamma\ge1$. The upper-level values are $\varphi_{\{1\}}(\gamma\mathbf1)=2+\tfrac12(1+\gamma)^{-2}$ and $\varphi_{\{2\}}(\gamma\mathbf1)=\tfrac12\big(2+5/(49+\gamma)\big)^2$. Both decrease in $\gamma$. At $\gamma=1$, the optimal support changes, and $\varphi^E$ jumps from $2.125$ to $2.205$. Hence $\gamma=1$ is a local minimizer of $\varphi^E$, but not of $\gamma\mapsto\varphi_{\{1\}}(\gamma\mathbf1)$ or $\gamma\mapsto\varphi_{\{2\}}(\gamma\mathbf1)$. In the region problem for $\{1\}$, the multiplier of the tie constraint is $\tfrac{25}{24}$.
\end{example}

On the real data of Section~\ref{sec:exact}, the minimizer of $\varphi^E$ in the scalar class is of this kind in $40$ of $300$ runs (Sect.~\ref{S-sec:num-scalar}). As in Remark~\ref{rem:losses}, Theorem~\ref{thm:scalarkkt} holds for every continuously differentiable loss $L$.

For $p\ge3$ and four or more optimal supports, it is open whether the KKT conditions are generically necessary. Then the tie gradients can be linearly dependent. For instance, if $X^{tr\top}X^{tr}=I_n$, then $f_{\{1,3\}}+f_{\{2,4\}}=f_{\{1,4\}}+f_{\{2,3\}}$ for all $\theta$, and a tie of three of these supports is a tie of all four.

\subsection{Cross-validation}\label{sec:cv}

In practice, penalties are often chosen by cross-validation. We extend Theorem~\ref{thm:scalarkkt} to this case. Let the data consist of $K\ge2$ blocks $(X_j,t_j)$ with $m_j$ rows, and let $\psi(z_1,\dots,z_K)=\sum_j\psi_j(z_j)$. In fold $k$, we train on all blocks except the $k$th one and validate on the $k$th one. An index $k$ denotes the previous objects in fold $k$, e.g.\ $A_k$ and $f_{k,S}$. The upper-level objective is $\Phi(\eta)\eqdef\sum_{k=1}^K\min\{\varphi_{k,S}(E\eta):S\in A_k(E\eta)\}$, $\eta\ge0$. By Theorem~\ref{thm:coeff}(a), $\sum_k\min_{F_k}L_k$ is a lower bound for all penalties $p_i$. Since the folds share the penalties, the optimal value can depend on the form of the penalty, and jumps can create local minimizers, even with one penalty per feature. The next example shows both effects. By Theorem~\ref{thm:cv}, the KKT conditions remain generically necessary.

\begin{example}\label{exm:cv}
Let $n=K=2$, $\kappa=1$, $E=X_1=X_2=I_2$, $t_1=(0,1)^\top$ and $t_2=(8,4)^\top$. In fold $1$, we train on block $2$ and validate on block $1$. Then $w_{1,\{1\}}(\theta)=8/(1+\theta_1)$ and $w_{1,\{2\}}(\theta)=4/(1+\theta_2)$, and $\{1\}$ is optimal if and only if $\theta_1\le3+4\theta_2$. In fold $2$, only $\{2\}$ is optimal, and $w_{2,\{2\}}(\theta)=1/(1+\theta_2)$. Let $\theta^\ast=(4,\tfrac14)$. In fold $1$, both supports are optimal at $\theta^\ast$, with $\varphi_{1,\{1\}}(\theta^\ast)=1.78$ and $\varphi_{1,\{2\}}(\theta^\ast)=2.42$. Hence, near $\theta^\ast$, it suffices to consider $\theta$ with $\theta_1\le3+4\theta_2$. For these $\theta$, $\Phi(\theta)=\tfrac12\big(65+64(1+\theta_1)^{-2}+(4-(1+\theta_2)^{-1})^2\big)$. This function decreases in $\theta_1$, and $\theta^\ast$ is its unique minimizer on the line $\theta_1=3+4\theta_2$. Hence $\theta^\ast$ is a local minimizer of $\Phi$, but not of $\varphi_{1,\{1\}}+\varphi_{2,\{2\}}$. For fold $1$ alone, the tie could be removed by raising $\theta_2$. Here, this increases the loss in fold $2$. The optimal value is about $38.62$ for ridge penalties and equal to $40$ for $\ell_1$ penalties.
\end{example}

The next lemma shows that ties are independent of each other, also if they occur in different folds. The theorem below is based on it.

\begin{lemma}\label{lem:cvgrad}
Let every set of at most $\min(n,3\kappa(K-1))$ columns of each $X_j$ be linearly independent. For each $k$, let $S_k$ be a support and $\mathcal T_k$ a set of at most two supports $T\ne S_k$. Let $\theta\ge0$ and $t=(t_1,\dots,t_K)$ with $t_j\in\nabla\psi_j(\R^{m_j})$ be such that, in each fold $k$, the supports in $\{S_k\}\cup\mathcal T_k$ have pairwise different solutions and the same value for $\theta$. Then the gradients of $f_{k,S_k}-f_{k,T}$, $k=1,\dots,K$, $T\in\mathcal T_k$, with respect to $t$ are linearly independent.
\end{lemma}

\begin{theorem}\label{thm:cv}
Let every set of at most $\min(n,3\kappa(K-1))$ columns of each $X_j$ be linearly independent. Let $p\le n-\kappa$ or $\kappa\le(n+1)/2$. For almost every $t=(t_1,\dots,t_K)$ with $t_j\in\nabla\psi_j(\R^{m_j})$, the following holds for all continuously differentiable validation losses, also if they depend on $t$. Let $\eta^\ast$ be a local minimizer of $\Phi$, and let $S_k\in A_k(E\eta^\ast)$ minimize $\varphi_{k,S}(E\eta^\ast)$ for all $k$. If $p\le2$ or $|A_k(E\eta^\ast)|\le3$ for all $k$, then $\eta^\ast$ is a KKT point of
\[
\min_{\eta\ge0}\ \sum_{k=1}^K\varphi_{k,S_k}(E\eta)\ \ \text{s.t.}\ \ f_{k,S_k}(E\eta)\le f_{k,T}(E\eta)\ \text{ for all }k\text{ and all supports }T .
\]
If $|A_k(E\eta^\ast)|\le3$ for all $k$, then LICQ holds at $\eta^\ast$ for this problem.
\end{theorem}

\begin{proof}
First, $\eta^\ast$ is a local minimizer of this problem. Indeed, if $\eta$ is feasible and near $\eta^\ast$, then $S_k\in A_k(E\eta)$ for all $k$. Hence $\sum_k\varphi_{k,S_k}(E\eta)\ge\Phi(\eta)\ge\Phi(\eta^\ast)=\sum_k\varphi_{k,S_k}(E\eta^\ast)$.

Next, we show that ties generically have linearly independent gradients. Since $K\ge2$, the training data of each fold satisfy Assumption~\ref{ass:kruskal}(a). By Lemma~\ref{lem:generictie}(a), applied to each fold, for almost every $t$, different supports in $A_k(E\eta)$ have different solutions for all $k$ and all $\eta\ge0$. Fix a set $\mathcal G\subseteq\{1,\dots,p\}$, and let $S_k$ and $\mathcal T_k$ be as in Lemma~\ref{lem:cvgrad}. By this lemma and the transversality theorem, the following holds for almost every $t$. Let $\eta_{\mathcal G}>0$ and $\eta_\ell=0$ for $\ell\notin\mathcal G$. If $S_k$ and all $T\in\mathcal T_k$ are optimal in fold $k$ for all $k$, then the gradients of $\eta\mapsto f_{k,S_k}(E\eta)-f_{k,T}(E\eta)$, $k=1,\dots,K$, $T\in\mathcal T_k$, with respect to $\eta_{\mathcal G}$ are linearly independent. Since there are finitely many choices of $\mathcal G$, $S_k$ and $\mathcal T_k$, almost every $t$ has this property for all of them.

Let $t$ be such a target, and let $\mathcal G\eqdef\{\ell:\eta^\ast_\ell>0\}$. If $|A_k(E\eta^\ast)|\le3$ for all $k$, then we choose $\mathcal T_k\eqdef A_k(E\eta^\ast)\setminus\{S_k\}$. The gradients of all active ties, restricted to $\mathcal G$, are linearly independent. As in the proof of Theorem~\ref{thm:scalarkkt}(a), LICQ holds, and $\eta^\ast$ is a KKT point.

Now let $p\le2$. The property above, applied to one or two ties in the same fold or in different folds, shows that the gradients of the active ties, restricted to $\mathcal G$, are nonzero and pairwise linearly independent. If $|\mathcal G|\le1$, then there is at most one active tie, and the assertion follows from the first case. If $|\mathcal G|=2$, then the assertion follows as in the proof of Theorem~\ref{thm:scalarkkt}(b).
\end{proof}

Thus, local minimizers of $\Phi$ can lie at ties (Example~\ref{exm:cv}), but under the assumptions of Theorem~\ref{thm:cv} they generically satisfy the KKT conditions of a smooth problem. The theorem includes the common case of a single ridge weight, i.e.\ $p=1$. By the proof, for almost every $t$, there is then no $\eta$ at which ties occur in two folds. The assumption on the columns of $X_j$ requires at least $\min(n,3\kappa(K-1))$ rows in each block. It is satisfied for generic data if each block has at least $n$ rows. Leave-one-out cross-validation is not covered, since its blocks have only one row.

\section{Exact Solution and Numerical Illustration}\label{sec:exact}

\subsection{Exact solution by linear systems}\label{sec:exactlin}

In this section, $g$ and $L$ are the squared losses. Then the sets $H_{S,I}$ are affine. By Theorems~\ref{thm:coeff} and~\ref{thm:localmin}, the optimal value and all local minimizers for feature-wise penalties can be computed from finitely many linear systems. For $U\subseteq\{1,\dots,n\}$ with $|U|\le\kappa$ and $I\subseteq U$ let $G_{U,I}\eqdef X^{tr\top}_UX^{tr}_I$, and consider
\begin{equation}\label{eq:system}
\begin{pmatrix}X^{val\top}_UX^{val}_U&G_{U,I}\\G_{U,I}^\top&0\end{pmatrix}\begin{pmatrix}w\\\zeta\end{pmatrix}=\begin{pmatrix}X^{val\top}_Ut^{val}\\X^{tr\top}_It^{tr}\end{pmatrix}.
\end{equation}
These are the optimality conditions for the minimization of $L$ over $\{w:c_{U,i}(w)=0\ \forall i\in I\}$. If every set of $\kappa$ columns of $X^{val}$ is linearly independent, then \eqref{eq:system} has a unique solution, which we denote by $(w^{U,I},\zeta^{U,I})$.

\begin{proposition}\label{prop:exact}
Let every set of $\kappa$ columns of $X^{val}$ be linearly independent.
\begin{enumerate}[label=(\alph*)]
\item The value $\mathrm{val}$ is the smallest of the values $L(w)$, $w=w^{U,I}$, over all $I\subseteq U$ with $|U|\le\kappa$ and $w_ic_{U,i}(w)\ge0$ for all $i\in U\setminus I$.
\item Let the data satisfy the conclusions of Theorem~\ref{thm:localmin}. Then the local minimizers of $(P_S)$ are the points $x$ with $x_i=0$ for $i\in I$ and $x_i=c_{S,i}(w)/w_i$ for $i\in S\setminus I$, where $I\subseteq S$ and $(w,\zeta)=(w^{S,I},\zeta^{S,I})$ satisfies $w_ic_{S,i}(w)>0$ for $i\in S\setminus I$ and $w_i\zeta_i>0$ for $i\in I$.
\end{enumerate}
\end{proposition}

\subsection{Pruned enumeration and mixed-integer formulation}\label{sec:algorithms}

Proposition~\ref{prop:exact}(a) requires $\sum_{k\le\kappa}\binom nk2^k$ systems. For $U\subseteq\{1,\dots,n\}$ let $\ell(U)$ be the minimum of $L$ over the vectors supported in $U$. Then $\ell(U')\le\ell(U)$ for $U\subseteq U'$, and $L(w^{U,I})\ge L(w^{U,I'})\ge\ell(U)$ for $I'\subseteq I$. In a depth-first search over all $U$ with $|U|\le\kappa$, let $\bar L$ be the smallest value found so far. We skip $U$ if $\ell(U)\ge\bar L$, and we skip $I$ and all sets containing $I$ if $L(w^{U,I})\ge\bar L$. We also skip all extensions of $U$ by later features if $\ell(U')\ge\bar L$, where $U'$ consists of $U$ and all later features. All other pairs are tested by Proposition~\ref{prop:exact}(a). Hence the search ends with $\bar L=\mathrm{val}$. The first value $\bar L$ comes from a greedy selection with exchanges of single features. The computation of $\mathrm{val}$ is NP-hard. To see this, let $X^{tr}=I_n$ and $t^{tr}=2\cdot\mathbf1$, so that $F=\{w:0\le w_i\le2,\ \|w\|_0\le\kappa\}$. Let $t^{val}=\mathbf1$, and let the columns of $X^{val}$ be the incidence vectors of three-element subsets of a set with $3\kappa$ elements. Then $\mathrm{val}=0$ if and only if $\kappa$ of these subsets form a partition. To decide this is NP-complete (cf.\ \citep{natarajan1995}).

The minimization of $L$ over $F$ can also be written as the convex mixed-integer quadratic problem
\begin{equation}\label{eq:miqp}
\begin{aligned}
\min_{w,z^+,z^-}\quad & L(w)\\
\text{s.t.}\quad & w^{\rm lo}_iz^-_i\le w_i\le w^{\rm up}_iz^+_i,\quad z^+_i+z^-_i\le1,\quad i=1,\dots,n,\\
& c^{\rm lo}_i(1-z^+_i)\le X^{tr\top}_i(t^{tr}-X^{tr}w)\le c^{\rm up}_i(1-z^-_i),\quad i=1,\dots,n,\\
& \textstyle\sum_{i=1}^n(z^+_i+z^-_i)\le\kappa,\quad z^+,z^-\in\{0,1\}^n .
\end{aligned}
\end{equation}
Summing up the sign conditions in $F$ gives $\|X^{tr}w-\tfrac12t^{tr}\|\le\tfrac12\|t^{tr}\|$ for $w\in F$ \citep[cf.][Theorem~2]{chamberlain1976}. Hence we can take $\tfrac12(X^{tr\top}_it^{tr}\mp\|X^{tr}_i\|\|t^{tr}\|)$ for $c^{\rm lo}_i\le0$ and $c^{\rm up}_i\ge0$. If $X^{tr}$ has full column rank, bounds $w^{\rm lo}_i\le0\le w^{\rm up}_i$ follow in the same way.

\subsection{Numerical results}\label{sec:numerics}

We compare the pruned enumeration with SCIP and Gurobi applied to \eqref{eq:miqp}, with a time limit of $60$ seconds on one core. All methods start from the same initial value $\bar L$. Table~\ref{tab:scale} shows the results for synthetic data and for the diabetes data with all squares and products of two features, which gives $n=64$. The pruned enumeration solves all instances with $\kappa\le7$ in at most $9$ seconds. Its effort grows quickly with $\kappa$, and for $\kappa=8$ it solves six of ten instances. Gurobi solves all synthetic instances with $n\le50$. For $\kappa=8$, it is more reliable there than the enumeration. It solves no diabetes instance with $\kappa\ge5$. For $n=100$, the size limit of our Gurobi licence is exceeded (Sect.~\ref{S-sec:num-scale}). In $42$ of the $45$ runs, no method improved the initial value.

\begin{table}[ht]
\centering
\caption{Number of solved instances out of five and mean time in seconds. Unsolved instances count with $60$ seconds.}
\label{tab:scale}
\footnotesize
\begin{tabular}{@{}lrr@{\qquad}rr@{\qquad}rr@{\qquad}rr@{}}
\toprule
 & & & \multicolumn{2}{c}{pruned enumeration} & \multicolumn{2}{c}{SCIP} & \multicolumn{2}{c}{Gurobi} \\
data & $n$ & $\kappa$ & solved & time & solved & time & solved & time \\
\midrule
synthetic & $30$ & $5$ & $5$ & $0.1$ & $5$ & $15.3$ & $5$ & $0.4$ \\
synthetic & $50$ & $5$ & $5$ & $0.5$ & $0$ & $60.0$ & $5$ & $6.5$ \\
synthetic & $50$ & $7$ & $5$ & $5.3$ & $0$ & $60.0$ & $5$ & $14.4$ \\
synthetic & $50$ & $8$ & $4$ & $28.5$ & $0$ & $60.0$ & $5$ & $33.7$ \\
synthetic & $100$ & $5$ & $5$ & $2.1$ & $0$ & $60.0$ & -- & -- \\
diabetes & $64$ & $3$ & $5$ & $0.1$ & $0$ & $60.0$ & $5$ & $6.2$ \\
diabetes & $64$ & $5$ & $5$ & $0.7$ & $0$ & $60.0$ & $0$ & $60.0$ \\
diabetes & $64$ & $6$ & $5$ & $2.8$ & $0$ & $60.0$ & $0$ & $60.0$ \\
diabetes & $64$ & $8$ & $2$ & $50.3$ & $0$ & $60.0$ & $0$ & $60.0$ \\
\bottomrule
\end{tabular}
\end{table}

Next, we use five public data sets with $n$ between $7$ and $12$, $\kappa\in\{3,5\}$ and $30$ random splits each into training, validation and test data, i.e.\ $300$ runs. We compare the exact solution with VS and HO-BS on a grid of $11$ values of $\gamma$ (Table~\ref{S-tab:realfull}). In all runs, the minimizer of $L$ over $F$ has $\kappa$ nonzero entries, so $\varphi$ has a global minimizer. The validation error of the exact solution is lower than that of HO-BS by $1.2\%$ to $17.6\%$ on average, depending on the data set and $\kappa$. The test error does not decrease significantly. All $p$-values of the corrected resampled $t$-test \citep{nadeau2003} are at least $0.50$.

We also ran a gradient method for the $n$ penalties (Sect.~\ref{S-sec:num-local}). Started from the solution of HO-BS, it finds the optimal value in $165$ of the $300$ runs. With ten random starting points, it finds it in $205$ runs, and the best value found is larger by at most $14.7\%$. By Proposition~\ref{prop:exact}(b), $31\,996$ of the $65\,370$ problems $(P_S)$ have a local minimizer, and it is always unique.

Finally, we consider the test error. Without the lower level, one would minimize $L$ without the sign conditions in $F$. This changes the solution in $289$ of the $300$ runs. The exact solution reduces the test error of this problem by $3.5\%$ on average, and by $23.1\%$ if only $5\%$ of the data are used for validation. However, HO-BS reduces it by $4.2\%$ and $28.3\%$. For the single data sets, the differences are not significant (Table~\ref{S-tab:role}).

This agrees with Theorem~\ref{thm:coeff}. The coefficients are fitted to the validation data, and the sign conditions limit the overfitting but do not prevent it. HO-BS uses the validation data only for one penalty. This is an advantage if training and test data have the same distribution. Table~\ref{tab:shift} shows a simulation that we designed for the opposite case. In the training data, two of the four true coefficients are larger by the factor $1+\alpha$, and two irrelevant features have the coefficient $\beta$. The validation and test data are not biased. The exact solution has the smallest test error for strong bias, and HO-BS otherwise. Hence feature-wise penalties can be useful for strongly biased training data if the validation data are not too few (Sect.~\ref{S-sec:num-role}).

\begin{table}[ht]
\centering
\caption{Simulation with biased training data, $n=10$, $\kappa=4$, $m_{tr}=200$, $m_{val}=50$. Mean test error minus noise variance over $100$ repetitions.}
\label{tab:shift}
\footnotesize
\begin{tabular}{@{}lrrrrr@{}}
\toprule
bias & $\alpha$ & $\beta$ & exact solution & HO-BS & without lower level \\
\midrule
none & $0$ & $0$ & $0.275$ & $0.094$ & $0.756$ \\
moderate & $0.5$ & $0.5$ & $0.419$ & $0.208$ & $0.756$ \\
strong & $1$ & $0$ & $0.401$ & $0.633$ & $0.756$ \\
strong & $1$ & $1$ & $0.481$ & $2.053$ & $0.756$ \\
\bottomrule
\end{tabular}
\end{table}

\section{Conclusions}\label{sec:concl}

With one penalty per feature, the optimal value of the bilevel problem is the value of a cardinality-constrained problem in the coefficients with sign conditions. It is the same for all separable convex penalties that vanish only at zero. For ridge penalties, training losses of generalized linear models and generic data, each local minimizer selects a single support and is nondegenerate there. The Karush--Kuhn--Tucker conditions are generically necessary. Under mild assumptions on the dimensions, this also holds for one or two penalty groups and for cross-validation with sufficiently large blocks. If features share a penalty, the optimal value can depend on the form of the penalty, and region boundaries can create local minimizers. On our real data, the exact solution reduces the validation error, but on average not the test error, compared with hold-out best-subset selection.

Two ideas may be useful for other problems. First, a bilevel problem reduces to a single-level problem if the lower-level optimality conditions can be solved for the upper-level variables. Second, if the lower level selects one of finitely many convex problems, the envelope theorem gives the derivatives of the value differences with respect to the data. Genericity then follows from rank conditions.

It is open whether the optimality conditions are necessary for at least three penalty groups and four optimal supports, for bounded penalties and for binary labels or counts. For cross-validation, the computation of the optimal value is open.

\section*{Declarations}

\paragraph{Funding.} The author received no funding for this work.

\paragraph{Competing interests.} The author has no competing interests to declare.

\paragraph{Data availability.} All data sets are public: diabetes and wine from scikit-learn, and the data sets $165$, $242$ and $186$ from the UCI Machine Learning Repository (\url{https://archive.ics.uci.edu}). The preprocessing is described in Sect.~\ref{S-sec:num-real}.

\paragraph{Code availability.} The implementation of the procedure of Section~\ref{sec:exact}, the baselines, the scripts for the reported numbers, and the raw results are available in a public Zenodo repository at \url{https://doi.org/10.5281/zenodo.25835921}.

\paragraph{Use of generative AI.} Claude (Anthropic, mainly Opus 5.5 and Opus 5.6) was used to draft and revise the results, the proofs and the text and to write and run the code. GitHub Copilot was used to check the code and to revise the manuscript. The author checked and revised the complete manuscript, including the appendix and all proofs, and takes full responsibility for the content.

\clearpage
\setcounter{section}{0}\setcounter{equation}{0}\setcounter{table}{0}\setcounter{figure}{0}
\renewcommand{\thesection}{S\arabic{section}}
\renewcommand{\thetable}{S\arabic{table}}
\renewcommand{\theequation}{S\arabic{equation}}
\renewcommand{\thefigure}{S\arabic{figure}}
\renewcommand{\theHsection}{S\arabic{section}}
\renewcommand{\theHtable}{S\arabic{table}}
\renewcommand{\theHequation}{S\arabic{equation}}
\renewcommand{\theHfigure}{S\arabic{figure}}
\renewcommand{\theHtheorem}{S\arabic{section}.\arabic{theorem}}
\begin{center}
{\LARGE Appendix}
\end{center}
\medskip

\noindent References to sections, statements, equations and tables without the prefix S refer to the main text. Section~\ref{S-sec:sproofs} contains the omitted proofs for Sections~\ref{sec:prelim}--\ref{sec:exact} of the main text, Section~\ref{S-sec:sexamples} further examples and Section~\ref{S-sec:snum} the numerical details. Indices are $1$-based, whereas the code uses $0$-based indices.

\section{Omitted proofs}\label{S-sec:sproofs}

The omitted proofs for Sections~\ref{sec:prelim}--\ref{sec:exact} are given in the order of the statements in the main text.

\begin{proof}[Proof of Lemma~\ref{lem:persupport}]
The objective is strictly convex on the vectors supported in $S$ and has a minimizer, and \eqref{eq:wS} is its first-order condition. The derivative of the left-hand side of \eqref{eq:wS} minus the right-hand side with respect to $w$ is $-M_S(\theta_S)$ at the solution. For $\theta\ge0$, $M_S(\theta_S)$ is positive definite, since $\nabla^2\psi$ is positive definite and the columns of $X^{tr}_S$ are linearly independent by Assumption~\ref{ass:standing}. Let $(\theta^0,t^0)$ be an arbitrary point with $\theta^0\ge0$ and $t^0\in\mathcal T_\psi$. The implicit function theorem, applied at the solution for $(\theta^0,t^0)$, gives a small Euclidean ball centred at $(\theta^0,t^0)$ on which $M_S(\theta_S)$ stays positive definite, $t$ stays in $\mathcal T_\psi$, and \eqref{eq:wS} defines a $C^\infty$ solution.

It remains to show that these local solutions define one common function. For $\theta\ge0$, this is clear, since the solution of \eqref{eq:wS} is unique. For $\theta$ with negative components, we compare two balls. If two of these balls intersect at $(\theta,t)$, then they both contain $(\theta^+,t)$, where $\theta^+\eqdef\max(\theta,0)$ componentwise. Indeed, for $\theta_i^0\ge0$ and $\theta_i<0$, we have $|\theta_i-\theta_i^0|=\theta_i^0-\theta_i>\theta_i^0=|\theta_i^+-\theta_i^0|$. For $\theta_i\ge0$, the distance to $\theta_i^0$ is unchanged. Thus $(\theta^+,t)$ is not farther from either centre. At $(\theta^+,t)$, \eqref{eq:wS} has a unique solution by the strict convexity of the problem on the vectors supported in $S$. Therefore the two local solutions coincide there.

Let $B$ be the intersection of the two balls, and let $B_0\subseteq B$ be the set of all points at which the two solutions coincide. We have shown that $B_0\ne\emptyset$. By continuity, $B_0$ is closed in $B$. It is also open in $B$, since $M_S$ is positive definite and the implicit function theorem gives a locally unique solution near every point of $B_0$. The set $B$ is convex and hence connected. Thus its only nonempty subset that is both open and closed in $B$ is $B$ itself, and $B_0=B$. Therefore the local solutions define one $C^\infty$ function on the union of all balls, which is an open neighbourhood of $\R^n_{\ge0}\times\mathcal T_\psi$. Inserting this solution into the objective gives the extension of $f_S$. The uniqueness of the solution of \eqref{eq:wS} for $\theta\ge0$ then follows from the strict convexity of the objective. This proves the assertion.
\end{proof}

\begin{proof}[Proof of Lemma~\ref{lem:envelope}]
The derivative of the objective with respect to the coefficients in $S$ is $X^{tr\top}_S(\nabla\psi(X^{tr}_Sw)-t^{tr})+\theta_S\circ w$. It vanishes at $w=w_S(\theta)$ by \eqref{eq:wS}. Hence, by the chain rule, only the explicit dependence of the objective on $\theta_i$ contributes, and $\partial_{\theta_i}f_S=\tfrac12w_{S,i}^2$ for $i\in S$. For $i\notin S$, $f_S$ does not depend on $\theta_i$. The remaining statements follow by subtraction.
\end{proof}

\begin{proof}[Proof of Proposition~\ref{thm:adjoint}]
By Lemma~\ref{lem:persupport}, $\varphi_S$ is $C^\infty$ and does not depend on $\theta_i$ for $i\notin S$. For $j\in S$, the chain rule, \eqref{eq:dw} with $U=S$ and the symmetry of $M_S(\theta_S)$ give
\[
\begin{aligned}
\partial_{\theta_j}\varphi_S(\theta)&=\nabla_wL(\hat w_S(\theta))_S^\top\frac{\partial w_S}{\partial\theta_j}(\theta)\\
&=-w_{S,j}(\theta)\,e_j^\top M_S(\theta_S)^{-1}\nabla_wL(\hat w_S(\theta))_S = w_{S,j}(\theta)\,\xi_{S,j}(\theta),
\end{aligned}
\]
where the last equality is the definition of $\xi_S(\theta)$.
\end{proof}

\begin{proof}[Proof of Proposition~\ref{prop:locmin}]
(a) Let $T\in A(\bar\theta)$. If $S\notin A(\bar\theta)$, then $f_S(\bar\theta)>f_T(\bar\theta)$. By continuity, $f_S>f_T$ near $\bar\theta$, so $S$ is not active there. Since there are finitely many supports, the first claim follows. Hence $\varphi(\theta)\ge\min\{\varphi_{T}(\theta):T\in A(\bar\theta)\}$ for $\theta\in\mathcal N\cap\R^n_{\ge0}$, with equality at $\bar\theta$. The right-hand side is continuous, which gives the second claim.

(b) This is \citep[Corollary~10]{S-fanghaeneldempe2009} on a compact neighbourhood of $\theta^\ast$ in $\R^n_{\ge0}$. The discrete variable is the support $S$, and the lower-level and upper-level objectives are $f_S(\theta)$ and $\varphi_S(\theta)$. The weak solutions considered there are the local minimizers of $\varphi$, since $\varphi$ is lower semicontinuous by (a). The regions $R_S$ are closed.
\end{proof}

\begin{proof}[Proof of Proposition~\ref{prop:wspace}]
By \eqref{eq:wS}, $w=w_S(x)$ means $x_iw_i=c_{S,i}(w)$ for $i\in S$. Both maps are continuous.
\end{proof}

\begin{proof}[Proof of Lemma~\ref{lem:priceout}]
Let $w\eqdef\hat w_S(\theta_S)$, and let $\theta^\tau$ coincide with $\theta_S$ on $S$ and equal $\tau$ elsewhere. By \eqref{eq:wS}, $w\in F$. These are the penalties in the proof of Theorem~\ref{thm:coeff}(b), and that proof shows that all global minimizers of (LL) for $\theta^\tau$ converge to $w$ as $\tau\to\infty$. Since $w$ has $\kappa$ nonzero entries, they are supported in $S$ for some $\tau\eqdef\bar\beta$. By uniqueness on $S$, $w$ is the only global minimizer for $\theta^{\bar\beta}$, and $f_{S'}(\theta^{\bar\beta})>f_S(\theta^{\bar\beta})$ for all $S'\ne S$, since a minimizer over the vectors supported in $S'$ with the same value would equal $w$. Now let $\theta$ be as in the lemma. By Lemma~\ref{lem:envelope}, every $f_{S'}$ is nondecreasing in each $\theta_j$. Hence $f_{S'}(\theta)\ge f_{S'}(\theta^{\bar\beta})>f_S(\theta^{\bar\beta})=f_S(\theta)$ for all $S'\ne S$. For every $w'$ with $\|w'\|_0\le\kappa$, there is a support $S'$ with $\mathrm{supp}\,w'\subseteq S'$. This gives the uniqueness of the global minimizer. The strict inequalities persist on a neighbourhood by continuity.
\end{proof}

\begin{proof}[Proof of Lemma~\ref{lem:coincide}]
Let (a) hold. Then $\hat w_T(\theta)$ is supported in $T\cap S$. It is feasible for the problem defining $f_S$ and attains $f_T(\theta)=f_S(\theta)$. By uniqueness (Lemma~\ref{lem:persupport}), $\hat w_T(\theta)=\hat w_S(\theta)$, which is (b). By Lemma~\ref{lem:envelope}, (b) implies (c). The components of $\nabla(f_S-f_T)$ on $T\setminus S$ are $-\tfrac12w_{T,j}^2$, so (c) implies (a). Finally, $S\setminus T\ne\emptyset$, since $|S|=|T|$ and $S\ne T$. If (b) holds, then $\hat w_S(\theta)=\hat w_T(\theta)$ vanishes on $S\setminus T$, so $w_S(\theta)$ does not have full support. Hence (b), and with it (a) and (c), fails if $w_S(\theta)$ has full support.
\end{proof}

\begin{proof}[Proof of Lemma~\ref{lem:supportloss}]
The vector $\hat w_S(\theta)$ is supported in $U\subseteq S$ and minimizes over vectors supported in $S$, hence over vectors supported in $U$. By uniqueness, $\hat w_S=\hat w_U$. Let $r\eqdef r_U(\theta_U)$. For $j\in S\setminus U$, the equation in \eqref{eq:wS} with index $j$ reads $X^{tr\top}_jr=\theta_jw_{S,j}$. Since $w_{S,j}=0$, we obtain $X^{tr\top}_jr=0$. Now let $j\notin S$ and suppose $X^{tr\top}_jr\ne0$. At $\hat w_U(\theta)$, the derivative of the objective with respect to $w_j$ is $-X^{tr\top}_jr\ne0$. Hence $\hat w_U(\theta)$ is not a minimizer over the vectors supported in $U\cup\{j\}$, and $f_{U\cup\{j\}}(\theta)<f_U(\theta)=f_S(\theta)$. Choose $S''\eqdef U\cup\{j\}\cup T$ with $T\subseteq S\setminus U$ and $|T|=\kappa-|U|-1$, which is possible since $|S\setminus U|\ge1$. Then $|S''|=\kappa$ and $f_{S''}(\theta)\le f_{U\cup\{j\}}(\theta)<f_S(\theta)$, contradicting $\theta\in R_S$.
\end{proof}

\begin{proof}[Proof of Lemma~\ref{lem:rank}]
Let $H\eqdef\nabla^2\psi(X^{tr}\hat w_U(\theta))$. If $\Pi_U^\top y=0$, then $y=X^{tr}_Uz$ with $z=M_U^{-1}X^{tr\top}_UHy$. Hence $M_Uz=X^{tr\top}_UHX^{tr}_Uz$, i.e.\ $\operatorname{diag}(\theta_U)z=0$, and $z$ vanishes outside $I$. Conversely, if $z$ vanishes outside $I$, then $X^{tr\top}_UHX^{tr}_Uz=M_Uz$ and $\Pi_U^\top X^{tr}_Uz=0$. The second claim follows by considering $\Pi_U^\top X^{tr}_Q$, since the columns in $I$ are linearly independent.
\end{proof}

\begin{proof}[Proof of Proposition~\ref{prop:reduction}]
Let $\mathcal T\eqdef A(\theta^\ast)\setminus\{S\}$.

(a) If $\theta^\ast_S$ is a local minimizer of $(P_S)$, the claim holds since $\varphi_S$ depends only on $\theta_S$. Conversely, let $\theta^\ast$ be a local minimizer of the region problem. For $x\in\R^\kappa_{\ge0}$ and $\alpha>0$ let $\theta(x)$ equal $x$ on $S$ and $\theta^\ast_j+\alpha\|x-\theta^\ast_S\|$ for $j\notin S$. We show that $\theta(x)\in R_S$ for some $\alpha$ and all $x$ near $\theta^\ast_S$. Then $\varphi_S(x)=\varphi_S(\theta(x))\ge\varphi_S(\theta^\ast)$ for these $x$. By continuity, only the supports $T\in\mathcal T$ matter. By Lemma~\ref{lem:coincide}, $w_{T,j}(\theta^\ast)\ne0$ for some $j\in T\setminus S$. Lemma~\ref{lem:envelope} yields two constants $c>0$ and $C>0$, common to all $T\in\mathcal T$, such that, near $\theta^\ast$, $\partial_{\theta_j}(f_S-f_T)\le-c$ for this $j$, $\partial_{\theta_i}(f_S-f_T)\le0$ for all $i\notin S$ and $\|\nabla_{\theta_S}(f_S-f_T)\|\le C$. Since $(f_S-f_T)(\theta^\ast)=0$, the mean value theorem gives $(f_S-f_T)(\theta(x))\le(C-c\alpha)\|x-\theta^\ast_S\|$ for $x$ near $\theta^\ast_S$. Choose $\alpha\ge C/c$.

(b) The KKT conditions read $\nabla\varphi_S+\sum_{T\in\mathcal T}\lambda_T\nabla(f_S-f_T)-\zeta=0$ with $\lambda\ge0$ and $0\le\zeta\perp\theta^\ast\ge0$. For $j\notin S$, the $j$-th component is $-\tfrac12\sum_{T\in\mathcal T,\,j\in T}\lambda_Tw_{T,j}^2-\zeta_j=0$ by Proposition~\ref{thm:adjoint} and Lemma~\ref{lem:envelope}. Hence $\zeta_j=0$, and $\lambda=0$ by Lemma~\ref{lem:coincide}. The remaining conditions are those of $(P_S)$.
\end{proof}

\begin{proof}[Proof of Theorem~\ref{thm:kktgeneric}, second part]
Let Assumption~\ref{ass:genpos} hold. As in the proof of Theorem~\ref{prop:genericfull}, let $\Phi_U(\theta_U)\eqdef X^{tr\top}_{U^c}\Pi_U(\theta_U)$.

\emph{Genericity.} Let $|U|\le\kappa-1$ and $I\subseteq U$, and consider all $\theta_U$ with $\theta_I=0$ and $\theta_{U\setminus I}>0$. First let $n-|U|+|I|>m_{tr}$. Suppose that $X^{tr\top}_{U^c}r_U(\theta_U)=0$. By \eqref{eq:wS}, $X^{tr\top}_Ir_U(\theta_U)=0$. By Assumption~\ref{ass:genpos}, the columns of $X^{tr}$ with indices in $U^c\cup I$ span $\R^{m_{tr}}$. Hence $r_U(\theta_U)=0$, and $w_U(\theta)$ vanishes outside $I$ by \eqref{eq:wS}. Thus $t^{tr}=\nabla\psi(X^{tr}_Iz)$ for some $z\in\R^{|I|}$, which fails for almost every $t^{tr}$ since $|I|<\kappa\le m_{tr}$. Now let $n-|U|+|I|\le m_{tr}$. Then $\Phi_U(\theta_U)$, the derivative of $X^{tr\top}_{U^c}r_U(\theta_U,t)$ with respect to $t$, has full row rank by Lemma~\ref{lem:rank}. By the transversality theorem \citep[Ch.~2, Sect.~3]{S-guillemin1974}, for almost every $t^{tr}$ and all of the finitely many pairs $(U,I)$, the derivative of $\theta_{U\setminus I}\mapsto X^{tr\top}_{U^c}r_U(\theta_U)$ has full row rank at every zero of this map. Fix such $t^{tr}$. If $X^{tr\top}_{U^c}r_U(\theta_U)=0$ for some $\theta_U$ as above, then both derivatives have full row rank, and hence $|U\setminus I|\ge n-|U|\ge2$.

\emph{Local form.} Suppose that support loss occurs at $\theta^\ast$. Let $U\eqdef\mathrm{supp}\,\hat w_S(\theta^\ast)$, $D\eqdef S\setminus U$, $I\eqdef\{i\in U:\theta^\ast_i=0\}$ and $q(\theta_U)\eqdef X^{tr\top}_{U^c}r_U(\theta_U)$. Then $q(\theta^\ast_U)=0$ by Lemma~\ref{lem:supportloss}. By the choice of $t^{tr}$, the matrix $J\eqdef\partial q/\partial\theta_{U\setminus I}(\theta^\ast_U)$ has full row rank.

Let $H\eqdef\nabla^2\psi(X^{tr}\hat w_U(\theta^\ast))$ and
\[
N\eqdef X^{tr\top}_{U^c}\Pi_U(\theta^\ast_U)HX^{tr}_{U^c}+\operatorname{diag}(\theta^\ast_{U^c}).
\]
Since $\Pi_U(\theta^\ast_U)H=H-HX^{tr}_UM_U(\theta^\ast_U)^{-1}X^{tr\top}_UH$, $N$ is the Schur complement of $M_U(\theta^\ast_U)$ in $X^{tr\top}HX^{tr}+\operatorname{diag}(\theta^\ast)$. The matrix $\Pi_U(\theta^\ast_U)H$ is symmetric. It is also positive semidefinite, since it is the Schur complement of $M_U(\theta^\ast_U)$ in the positive semidefinite matrix
\[
\begin{pmatrix}M_U(\theta^\ast_U)&X^{tr\top}_UH\\HX^{tr}_U&H\end{pmatrix}
=\begin{pmatrix}X^{tr\top}_U\\\mathrm{Id}\end{pmatrix}H\begin{pmatrix}X^{tr}_U&\mathrm{Id}\end{pmatrix}+\begin{pmatrix}\operatorname{diag}(\theta^\ast_U)&0\\0&0\end{pmatrix}.
\]
We show that $N$ is positive definite. Let $z^\top Nz=0$. Both terms in $N$ are positive semidefinite, so $\Pi_U(\theta^\ast_U)HX^{tr}_{U^c}z=0$. By symmetry, $\Pi_U(\theta^\ast_U)H=H\Pi_U(\theta^\ast_U)^\top$. Since $H$ is nonsingular, we obtain $\Phi_U(\theta^\ast_U)^\top z=\Pi_U(\theta^\ast_U)^\top X^{tr}_{U^c}z=0$. The matrix $\Phi_U(\theta^\ast_U)$ has full row rank, hence $z=0$.

For $c\in\R^{U^c}$ and $D'\subseteq U^c$ with $|D'|=|D|$ let
\[
\chi_{D'}(c)\eqdef c_{D'}^\top N_{D'D'}^{-1}c_{D'}=\max_{\mathrm{supp}\,z\subseteq D'}\big(2c^\top z-z^\top Nz\big).
\]
The maximum is attained only at the vector $z$ with $z_{D'}=N_{D'D'}^{-1}c_{D'}$. Let $d\in\R^n$ be such that $\theta(\tau)\eqdef\theta^\ast+\tau d\ge0$ for all small $\tau>0$, and let $c$ be the derivative of $q$ at $\theta^\ast_U$ in the direction $d_U$. Since $q(\theta^\ast_U)=0$, we have $q(\theta_U(\tau))=\tau c+o(\tau)$. We claim that
\begin{equation}\label{S-eq:expand}
f_{U\cup D'}(\theta(\tau))=f_U(\theta(\tau))-\tfrac{\tau^2}2\chi_{D'}(c)+o(\tau^2)\qquad(\tau\downarrow0).
\end{equation}
For $z\in\R^{D'}$, let $F_\tau(z)$ be the minimum of the objective of (LL) for $\theta=\theta(\tau)$ over all $w$ with $\mathrm{supp}\,w\subseteq U\cup D'$ and $w_{D'}=z$. Then $F_\tau(0)=f_U(\theta(\tau))$ and $\min_zF_\tau(z)=f_{U\cup D'}(\theta(\tau))$. The function $F_\tau$ is strictly convex. The derivative of the objective with respect to $w_U$ vanishes at the minimizer. Hence $\nabla F_\tau(z)$ is the derivative of the objective with respect to $w_{D'}$ there, and
\[
\nabla F_\tau(0)=-X^{tr\top}_{D'}r_U(\theta_U(\tau))=-q(\theta_U(\tau))_{D'}=-\tau c_{D'}+o(\tau).
\]
The Hessian of $F_\tau$ is the Schur complement of the $U$-block in the Hessian of the objective on the vectors supported in $U\cup D'$. It is continuous in $(z,\tau)$ and equals $N_{D'D'}$ for $z=0$ and $\tau=0$. Let $z_\tau$ be the minimizer of $F_\tau$. Since $\nabla F_0(0)=-q(\theta^\ast_U)_{D'}=0$, we have $z_0=0$, and $z_\tau\to0$ by the continuity of $\hat w_{U\cup D'}$. Therefore
\[
0=\nabla F_\tau(z_\tau)=-\tau c_{D'}+o(\tau)+\big(N_{D'D'}+o(1)\big)z_\tau,
\]
and thus $z_\tau=\tau N_{D'D'}^{-1}c_{D'}+o(\tau)$. By Taylor's formula,
\begin{align*}
F_\tau(z_\tau)&=F_\tau(0)-\tau c_{D'}^\top z_\tau+\tfrac12z_\tau^\top N_{D'D'}z_\tau+o(\tau^2)\\
&=F_\tau(0)-\tau^2\chi_{D'}(c)+\tfrac{\tau^2}2\chi_{D'}(c)+o(\tau^2).
\end{align*}
This is \eqref{S-eq:expand}.

\emph{An open cone.} Let $\mathcal O$ be the set of all $c\in\R^{U^c}$ with $\chi_D(c)>\chi_{D'}(c)$ for all $D'\subseteq U^c$ with $|D'|=|D|$ and $D'\ne D$. By \eqref{S-eq:expand}, these are the directions $c$ along which, up to second order, $S=U\cup D$ has a smaller value than all other supports $U\cup D'$. There are finitely many sets $D'$, and the functions $\chi_{D'}$ are continuous. Hence $\mathcal O$ is open. Since $\chi_{D'}(sc)=s^2\chi_{D'}(c)$ for all $s\in\R$, $\mathcal O$ is a cone with $\mathcal O=-\mathcal O$. It remains to show that $\mathcal O\ne\emptyset$. Let $z^0\in\R^{U^c}$ with $\mathrm{supp}\,z^0=D$ and $c^0\eqdef Nz^0$. The function $z\mapsto2c^{0\top}z-z^\top Nz$ is strictly concave on $\R^{U^c}$, and $z^0$ is its unique maximizer. Since $\mathrm{supp}\,z^0=D$, its maximal value is $\chi_D(c^0)$. If $D'\ne D$ and $|D'|=|D|$, then $D\not\subseteq D'$. Hence $z^0$ is not supported in $D'$, and $\chi_{D'}(c^0)<\chi_D(c^0)$. Thus $c^0\in\mathcal O$.

\emph{Feasible directions.} Let $J_I\eqdef\partial q/\partial\theta_I(\theta^\ast_U)$, and let $\mathcal C$ be the set of all $d_U$ with $d_I\ge0$ and $c\eqdef Jd_{U\setminus I}+J_Id_I\in\mathcal O$. Here, $c$ is the derivative of $q$ at $\theta^\ast_U$ in the direction $d_U$. Let $d_U\in\mathcal C$. We extend $d_U$ to $d\in\R^n$ by $d_D\eqdef0$ and $d_j\eqdef\alpha$ for $j\notin S$, with $\alpha>0$ chosen below, and put $\theta(\tau)\eqdef\theta^\ast+\tau d$. We show that $\theta(\tau)\in R_S$ for all small $\tau>0$.

First, $\theta(\tau)\ge0$ for small $\tau>0$, since $\theta^\ast_{U\setminus I}>0$ and all other components of $d$ are nonnegative. Next, let $T\ne S$ be a support. We distinguish three cases.
\begin{enumerate}[label=(\arabic*)]
\item Let $f_T(\theta^\ast)>f_S(\theta^\ast)$. By continuity, $f_T(\theta(\tau))>f_S(\theta(\tau))$ for small $\tau>0$.
\item Let $f_T(\theta^\ast)=f_S(\theta^\ast)$ and $\hat w_T(\theta^\ast)=\hat w_S(\theta^\ast)$. Then $U\subseteq T$. Hence $T=U\cup D'$ with $D'\subseteq U^c$, $|D'|=|D|$ and $D'\ne D$. We apply \eqref{S-eq:expand} to $S=U\cup D$ and to $T$. Since $c\in\mathcal O$,
\[
(f_S-f_T)(\theta(\tau))=\tfrac{\tau^2}2\big(\chi_{D'}(c)-\chi_D(c)\big)+o(\tau^2)<0
\]
for small $\tau>0$.
\item Let $f_T(\theta^\ast)=f_S(\theta^\ast)$ and $\hat w_T(\theta^\ast)\ne\hat w_S(\theta^\ast)$. By Lemma~\ref{lem:coincide}, $w_{T,j}(\theta^\ast)\ne0$ for some $j\in T\setminus S$. By Lemma~\ref{lem:envelope}, the derivative of $\tau\mapsto(f_S-f_T)(\theta(\tau))$ at $\tau=0$ is
\[
\nabla_{\theta_S}(f_S-f_T)(\theta^\ast)^\top d_S-\tfrac\alpha2\sum_{j\in T\setminus S}w_{T,j}(\theta^\ast)^2.
\]
The first term does not depend on $\alpha$, and the sum is positive. Hence the derivative is negative if $\alpha$ is large, and then $(f_S-f_T)(\theta(\tau))<0$ for small $\tau>0$.
\end{enumerate}
There are finitely many supports $T$. We can therefore choose one $\alpha$ for all $T$ in case (3), and $\theta(\tau)\in R_S$ for all small $\tau>0$.

\emph{Conclusion.} Let $\nu\eqdef\nabla_{\theta_U}\varphi_S(\theta^\ast)$. Since $\varphi_S$ depends only on $\theta_S$ and $\theta^\ast$ is a local minimizer, $\nu^\top d_U\ge0$ for all $d_U\in\mathcal C$. The set $\{d_{U\setminus I}:Jd_{U\setminus I}\in\mathcal O\}$ is nonempty, open and symmetric, since $J$ is onto and $\mathcal O=-\mathcal O$. With $d_I=0$, we obtain $\nu_{U\setminus I}^\top d_{U\setminus I}=0$ on this set, and $\nu_{U\setminus I}=0$. For $i\in I$, $\mathcal C$ contains a vector with $d_I=e_i$, since $J$ is onto. Hence $\nu_i\ge0$. Moreover, $\partial_{\theta_v}\varphi_S(\theta^\ast)=w_{S,v}\xi_{S,v}=0$ for $v\in D$. Thus $\theta^\ast_S$ is a KKT point of $(P_S)$. Its multipliers, extended by zero, are multipliers of the region problem.
\end{proof}

\begin{proof}[Proof of Lemma~\ref{lem:signs}]
(a) Let $w\eqdef w_S(x)$ have the signs $\sigma$ and $w'\eqdef w_S(x')$ the signs $-\sigma$. Then $\sigma_i(w-w')_i>0$ and $\sigma_i\big(c_{S,i}(w')-c_{S,i}(w)\big)\le0$ for all $i\in S$. Since $c_S$ is the negative gradient of $g$ on the vectors supported in $S$, this contradicts the strict convexity of $g$ on these vectors.

(b) Let $x$ be such a local minimizer, let $w\eqdef w_S(x)$ and $\mathcal P_\sigma\eqdef\{u\in\R^\kappa:\sigma_iu_i\ge0,\ \sigma_ic_{S,i}(u)\ge0\ \forall i\in S\}$. Let $u\in\R^\kappa$ be near $w$. Since $w$ has no zero entry, $u$ has the signs $\sigma$. Hence $u\in\mathcal P_\sigma$ if and only if $u_ic_{S,i}(u)\ge0$ for all $i\in S$. By Proposition~\ref{prop:wspace}, this holds if and only if $u=w_S(x')$ for some $x'\ge0$, namely $x'_i=c_{S,i}(u)/u_i$. Since $w$ has no zero entry, the right-hand side is locally Lipschitz continuous in $u$ near $w$. Hence $x'$ is near $x$ if $u$ is near $w$. Since $x$ is a local minimizer of $(P_S)$, we obtain $L(u)=\varphi_S(x')\ge\varphi_S(x)=L(w)$ for all $u\in\mathcal P_\sigma$ near $w$. Hence $w$ is a local minimizer of $L$ over $\mathcal P_\sigma$. This set is a convex polyhedron, since $c_S$ is affine. Therefore $w$ is the unique minimizer of $L$ over $\mathcal P_\sigma$, and $w$ determines $x$. By (a), this proves (b).
\end{proof}

\begin{proof}[Proof of Lemma~\ref{lem:generic}]
There are finitely many choices of $S$, $S'$, $I$, $I'$, $D$ and $U$. It therefore suffices to consider one of them. We use the transversality theorem \citep[Ch.~2, Sect.~3]{S-guillemin1974} in the following form. If the derivative of a $C^\infty$ map $(y,t)\mapsto\Psi(y,t)$ has full row rank at every zero of $\Psi$, then, for almost every $t$, the derivative of $\Psi(\cdot,t)$ has full row rank at every zero of $\Psi(\cdot,t)$. In particular, if $\Psi$ has more components than $y$, then $\Psi(\cdot,t)$ has no zero for almost every $t$.

(d) By Lemma~\ref{lem:rank}, the derivative $X^{tr\top}_D\Pi_U(x_U)$ of $X^{tr\top}_Dr_U(x_U,t)$ with respect to $t$ has the rank $\operatorname{rank}X^{tr}_{D\cup I}-|I|$. Since $D\cup I\subseteq S$, this number equals $|D|$ by Assumption~\ref{ass:standing}. Hence the derivative has full row rank, and (d) follows for almost every $t^{tr}$.

(a) First, we show that the critical points are nondegenerate. The first part of \eqref{eq:crit} consists of $\kappa$ equations. Its derivative with respect to $t^{val}$ is $-X^{val\top}_S$, which is onto by Assumption~\ref{ass:kruskal}(b). The second part consists of $|I|$ equations and does not depend on $t^{val}$. Its derivative with respect to $w$ consists of the rows of $-G_S(w)$ with indices in $I$. They are linearly independent, since $G_S(w)$ is nonsingular. Hence the derivative of the system \eqref{eq:crit} with respect to $(w,\zeta,t^{val})$ has full row rank. By the transversality theorem, for almost every $t^{val}$, the derivative with respect to $(w,\zeta)$ has full row rank at every solution. This derivative is the square matrix
\[
\begin{pmatrix}B&G_S(w)_{\cdot I}\\-G_S(w)_{I\cdot}&0\end{pmatrix},
\]
where $B$ is the Hessian of the Lagrangian $L-\sum_{i\in I}\zeta_ic_{S,i}$ with respect to $w$. Hence it is nonsingular. The tangent space of $H_{S,I}$ at $w$ is $\ker G_S(w)_{I\cdot}$, and the Hessian of $L$ on $H_{S,I}$ is the restriction of $B$ to this space. Let $v$ be in the kernel of this restriction. Then $Bv$ is orthogonal to $\ker G_S(w)_{I\cdot}$, i.e.\ $Bv+G_S(w)_{\cdot I}\mu=0$ for some $\mu\in\R^{|I|}$. Thus $(v,\mu)$ is in the kernel of the matrix above, and $v=0$. Hence $w$ is nondegenerate.

Next, let $j\in S$. We show that no critical point satisfies $w_j=0$. Consider the map $(w,t)\mapsto(w_j,c_{S,I}(w))$ with $t^{tr}=t$. The derivative of $c_{S,I}(w)$ with respect to $t$ is $X^{tr\top}_I$, which is onto by Assumption~\ref{ass:standing}, and $w_j$ does not depend on $t$. Hence the derivative of this map with respect to $(w,t)$ has full row rank. By the transversality theorem, for almost every $t^{tr}$, the gradients of $w_j$ and $c_{S,i}$, $i\in I$, with respect to $w$ are linearly independent at all $w\in H_{S,I}$ with $w_j=0$. Fix such $t^{tr}$, and add the equation $w_j=0$ to \eqref{eq:crit}. As above, the derivative of this larger system with respect to $(w,\zeta,t^{val})$ has full row rank at every solution. The system has $\kappa+|I|+1$ equations and only $\kappa+|I|$ unknowns $(w,\zeta)$. Hence it has no solution for almost every $t^{val}$.

(b) Let $j\in S\setminus I$. We add the equation $c_{S,j}(w)=0$ to \eqref{eq:crit}. The gradients of $c_{S,i}$, $i\in I\cup\{j\}$, are linearly independent, since $G_S(w)$ is nonsingular. As in the proof of (a), the larger system has no solution for almost every $t^{val}$.

(c) Consider all solutions of \eqref{eq:crit} at which the derivative with respect to $(w,\zeta)$ is nonsingular. By the implicit function theorem, $(w,\zeta)$ is locally a $C^\infty$ function of $t^{val}$. Countably many such local functions on open balls suffice to describe all these solutions. Let $w(t^{val})$ be one of them, and let $\hat w$ be $w$ extended by zero. We compute the derivative of the critical value $L(\hat w(t^{val}))$. By \eqref{eq:crit}, $\nabla_wL(w)_S=\sum_{i\in I}\zeta_i\nabla c_{S,i}(w)$. Since $c_{S,i}(w(t^{val}))=0$ for all $t^{val}$ and $i\in I$, the dependence of $w$ on $t^{val}$ does not contribute. Only the explicit dependence of $L$ on $t^{val}$ remains, and the derivative is $-X^{val}\hat w$. Now take two such functions, one for $(S,I)$ and one for $(S',I')$, with extensions $\hat w$ and $\hat w'$. If $\hat w\ne\hat w'$, then the derivative of the difference of the two critical values is $X^{val}(\hat w'-\hat w)$. The vector $\hat w'-\hat w$ has at most $2\kappa$ nonzero entries, so this derivative is nonzero by Assumption~\ref{ass:kruskal}(b). Hence the points $t^{val}$ with $\hat w\ne\hat w'$ at which the two values coincide form a manifold of dimension $m_{val}-1$, which is a null set. There are countably many pairs of such functions. By (a), for almost every $t^{val}$, all critical points are described by these functions, and (c) follows.
\end{proof}

\begin{proof}[Proof of Proposition~\ref{thm:tiestructure}]
If the gradient vanishes, then $w_S(\theta)$ vanishes on $S\setminus S'$ by Lemma~\ref{lem:envelope}. Being optimal over $S$ and feasible for $C$, it solves the strictly convex problem on $C$, so $\hat w_S=\hat w_C$. Likewise, $\hat w_{S'}=\hat w_C$. Conversely, $\hat w_S=\hat w_{S'}$ forces both vectors to be supported in $C$ and hence to equal $\hat w_C$. Then the gradient vanishes, $f_S=f_C=f_{S'}$ and $\varphi_S=\varphi_{S'}$. Finally, by \eqref{eq:wS}, $\hat w_C$ solves the problem on $S$ if and only if $X_k^{tr\top}r_C(\theta_C)=0$ for all $k\in S\setminus S'$. The same holds for $S'$.
\end{proof}

\begin{proof}[Proof of Proposition~\ref{prop:restricted}]
(a) Since $\varphi^E(\eta)=\varphi(E\eta)$ and $\varphi$ is lower semicontinuous by Proposition~\ref{prop:locmin}(a), $\varphi^E$ is lower semicontinuous. Let $\eta^\ast$ be a local minimizer of $\varphi^E$ and $S\in A^\ast(E\eta^\ast)$. For $\eta\in R^E_S$ near $\eta^\ast$, we have $\varphi_S(E\eta)\ge\varphi^E(\eta)\ge\varphi^E(\eta^\ast)=\varphi_S(E\eta^\ast)$.

Conversely, suppose that $\eta^\ast$ is not a local minimizer of $\varphi^E$. Then there are $\eta^k\to\eta^\ast$ with $\varphi^E(\eta^k)<\varphi^E(\eta^\ast)$. Since there are finitely many supports, we may assume that $\varphi^E(\eta^k)=\varphi_S(E\eta^k)$ for all $k$ with a fixed $S\in A(E\eta^k)$, i.e.\ $\eta^k\in R^E_S$. By continuity, $S\in A(E\eta^\ast)$ and $\varphi_S(E\eta^\ast)\le\varphi^E(\eta^\ast)$, so $S\in A^\ast(E\eta^\ast)$. Since $\varphi_S(E\eta^k)<\varphi_S(E\eta^\ast)$, $\eta^\ast$ is not a local minimizer of $\min\{\varphi_S(E\eta):\eta\in R^E_S\}$.

(b) For every $\eta\ge0$, we have $E\eta\ge0$ and hence $\varphi^E(\eta)=\varphi(E\eta)\ge\mathrm{val}$. Taking the infimum over $\eta$ gives the assertion.
\end{proof}

\begin{proof}[Proof of Lemma~\ref{lem:tgrad}]
Since $w_S(\theta,t)$ satisfies the first-order condition \eqref{eq:wS}, only the explicit dependence on $t$ contributes to $\nabla_tf_S$. Hence $\nabla_t(f_S-f_T)=X^{tr}(\hat w_T-\hat w_S)$, and (a) follows from Assumption~\ref{ass:kruskal}(a). For (b), let the two gradients $X^{tr}(\hat w_T-\hat w_S)$ and $X^{tr}(\hat w_{T'}-\hat w_S)$ be linearly dependent. The columns of $X^{tr}$ with indices in $U\eqdef S\cup T\cup T'$ are linearly independent. Therefore $\hat w_S$, $\hat w_T$ and $\hat w_{T'}$ lie on a line. The objective of (LL) with $t^{tr}=t$ is strictly convex on the vectors supported in $U$. Hence it takes no value at three different points of a line. This contradicts $f_S=f_T=f_{T'}$.
\end{proof}

\begin{proof}[Proof of Lemma~\ref{lem:generictie}]
There are finitely many sets $\mathcal G$. We fix one of them and consider all $\eta$ with $\eta_{\mathcal G}>0$ and $\eta_\ell=0$ for $\ell\notin\mathcal G$.

(a) Let $S\ne T$ be in $A(E\eta)$ with $\hat w_S(E\eta)=\hat w_T(E\eta)$, and let $U\eqdef\mathrm{supp}\,\hat w_S(E\eta)$. Then $U\subseteq S\cap T$, so $|U|\le\kappa-1$ and $U\ne S$. Lemma~\ref{lem:supportloss} gives
\begin{equation}\label{S-eq:losseta}
X^{tr\top}_{U^c}r_U((E\eta)_U)=0.
\end{equation}
There are finitely many sets $U$. It therefore suffices to show that, for fixed $U$ with $|U|\le\kappa-1$ and almost every $t^{tr}$, \eqref{S-eq:losseta} has no solution $\eta$. We compare the number of variables with the rank of the derivative with respect to $t^{tr}$.

The left-hand side of \eqref{S-eq:losseta} depends only on the components $\eta_\ell$ with $\ell\in\mathcal G$ and $G_\ell\cap U\ne\emptyset$. Let $q$ be their number. Then $q\le\min(p,|U|)$. The set $I\eqdef\{i\in U:(E\eta)_i=0\}$ depends only on $U$ and $\mathcal G$. By Lemma~\ref{lem:rank}, the derivative of the left-hand side with respect to $t^{tr}$ has the constant rank $\rho\eqdef\operatorname{rank}X^{tr}_{U^c\cup I}-|I|$. The set $U^c\cup I$ has $n-|U|+|I|$ elements. By Assumption~\ref{ass:kruskal}(a), we obtain $\rho\ge\min(n-|U|,3\kappa-|I|)$. We show that $\rho>q$. First, $3\kappa-|I|\ge3\kappa-|U|>|U|\ge q$. Second, $n-|U|\ge n-\kappa+1$. If $p\le n-\kappa$, then this number is larger than $p\ge q$. If $\kappa\le(n+1)/2$, then it is at least $\kappa>|U|\ge q$. Hence $\rho>q$. As in the proof of Theorem~\ref{prop:genericfull}, the solutions of \eqref{S-eq:losseta} lie in countably many manifolds of dimension $q+m_{tr}-\rho<m_{tr}$ in the space of the $q$ components of $\eta$ and $t^{tr}$. Their projections onto the $t^{tr}$-coordinates are null sets.

(b), (c) Let $S,T,T'$ be distinct supports, and let $\Omega$ be the set of all $(\eta_{\mathcal G},t)$ with $\eta_{\mathcal G}>0$ and $t\in\mathcal T_\psi$ for which $\hat w_S(E\eta,t)$, $\hat w_T(E\eta,t)$ and $\hat w_{T'}(E\eta,t)$ are pairwise different. This set is open. At every zero of
\[
(\eta_{\mathcal G},t)\mapsto\big((f_S-f_T)(E\eta,t),\,(f_S-f_{T'})(E\eta,t)\big)
\]
in $\Omega$, the derivative with respect to $t$ has full row rank by Lemma~\ref{lem:tgrad}(b). By the transversality theorem, which also holds on the open set $\Omega$ (see the proof of Theorem~\ref{thm:restricted}), for almost every $t$, the derivative with respect to $\eta_{\mathcal G}$ has full row rank at every zero in $\Omega$. By (a), for almost every $t$, all $\eta$ with $S,T,T'\in A(E\eta)$ are such zeros. This proves (c), since two vectors in $\R^{|\mathcal G|}$ can only be linearly independent if $|\mathcal G|\ge2$. In the same way, (b) follows from Lemma~\ref{lem:tgrad}(a) for the single function $f_S-f_T$.
\end{proof}

\begin{proof}[Proof of Lemma~\ref{lem:cvgrad}]
Let $h_{k,T}\eqdef f_{k,S_k}-f_{k,T}$ for $T\in\mathcal T_k$, and let $\hat w_{k,S}$ be the solution for $S$ in fold $k$ at $\theta$.
As in the proof of Lemma~\ref{lem:tgrad}, block $j$ of the gradient of $h_{k,T}$ with respect to $t=(t_1,\dots,t_K)$ is
\[
X_j(\hat w_{k,T}-\hat w_{k,S_k})\quad(j\ne k),
\qquad
0\quad(j=k).
\]
Let $\sum_{k,T}\lambda_{k,T}\nabla_t h_{k,T}=0$, and set
\[
d_k\eqdef\sum_{T\in\mathcal T_k}\lambda_{k,T}
\big(\hat w_{k,T}-\hat w_{k,S_k}\big).
\]
In block $j$ of the sum, we obtain
\[
X_j\sum_{k\ne j}d_k=0.
\]
The vector $\sum_{k\ne j}d_k$ has at most $3\kappa(K-1)$ nonzero entries: for each $k\ne j$, $d_k$ is supported in the union of $S_k$ and the at most two supports $T\in\mathcal T_k$, hence in at most $3\kappa$ coordinates. By the column-independence assumption, $X_j$ has no nonzero vector in its kernel with this many nonzero entries. Therefore
\[
\sum_{k\ne j}d_k=0,\qquad j=1,\dots,K.
\]
Let $D\eqdef\sum_{k=1}^K d_k$. The preceding identities give $d_j=D$ for every $j$. Summing $d_j=D$ over $j$ gives $D=KD$, hence $(K-1)D=0$ and $D=0$. It follows that $d_k=0$ for every $k$.

Fix $k$, and suppose that $\lambda_{k,T}\ne0$ for some $T\in\mathcal T_k$. Then $d_k=0$ states that the solutions $\hat w_{k,S_k}$ and $\hat w_{k,T}$, $T\in\mathcal T_k$, have linearly dependent differences. If $\mathcal T_k$ contains one support $T$, this contradicts $\hat w_{k,T}\ne\hat w_{k,S_k}$. If $\mathcal T_k$ contains two supports $T,T'$, then Lemma~\ref{lem:tgrad}(b), applied to the training data of fold $k$, which satisfy Assumption~\ref{ass:kruskal}(a) since $K\ge2$, shows that the two difference gradients with respect to the training target are linearly independent. Hence the three solutions cannot have linearly dependent differences, and the coefficients $\lambda_{k,T}$ and $\lambda_{k,T'}$ vanish. This argument applies to every fold, so all coefficients $\lambda_{k,T}$ vanish.
\end{proof}

\begin{proof}[Proof of Proposition~\ref{prop:exact}]
(a) Let $w=w^{U,I}$ satisfy the sign conditions, and extend $w$ by zero. Since $\partial_ig(w)=-c_{U,i}(w)$ for $i\in U$, $c_{U,i}(w)=0$ for $i\in I$ and $w_i=0$ for $i\notin U$, we have $w\in F$ and hence $L(w)\ge\mathrm{val}$. It remains to show that $\mathrm{val}$ is attained at such a point. Let $w$ minimize $L$ over $F$, and let $U\eqdef\mathrm{supp}\,w$ and $I\eqdef\{i\in U:c_{U,i}(w)=0\}$. For $i\in U\setminus I$, we have $w_ic_{U,i}(w)>0$, and this remains valid near $w$. Hence all $u$ near $w$ with $\mathrm{supp}\,u\subseteq U$ and $c_{U,i}(u)=0$ for $i\in I$ lie in $F$. Thus $w$ is a local minimizer of $L$ over an affine set. Since $L$ is strictly convex on the vectors supported in $U$, $w$ is the unique global minimizer over this set, i.e.\ $w=w^{U,I}$.

(b) First, let $x$ be a local minimizer of $(P_S)$, $w\eqdef w_S(x)$ and $I\eqdef\{i\in S:x_i=0\}$. By Theorem~\ref{thm:localmin}(a), $w$ is a critical point of $L$ on $H_{S,I}$ and has no zero entry. Since $L$ is strictly convex and $H_{S,I}$ is affine, $w=w^{S,I}$. Let $\zeta\eqdef\zeta^{S,I}$. By \eqref{eq:wS}, $c_{S,i}(w)=x_iw_i$ for $i\in S$. For $i\in S\setminus I$, this gives $x_i=c_{S,i}(w)/w_i$ and $w_ic_{S,i}(w)=x_iw_i^2>0$.

To prove the condition on $\zeta$, let $\hat\zeta\in\R^\kappa$ coincide with $\zeta$ on $I$ and vanish on $S\setminus I$. The first row of \eqref{eq:system} reads $G_{S,I}\zeta=-\nabla_wL(\hat w_S(x))_S$. Since $x_I=0$, we have $M_S(x)\hat\zeta=G_{S,I}\zeta$. By the definition of $\xi_S$, it follows that $\xi_S(x)=\hat\zeta$, and Proposition~\ref{thm:adjoint} gives
\begin{equation}\label{S-eq:dphizeta}
\partial_i\varphi_S(x)=w_i\zeta_i\quad(i\in I),\qquad\partial_i\varphi_S(x)=0\quad(i\in S\setminus I).
\end{equation}
By Theorem~\ref{thm:localmin}(a), $w_i\zeta_i>0$ for $i\in I$.

Conversely, let $I$, $(w,\zeta)$ and $x$ be as stated. By the sign conditions, $w$ has no zero entry and $x_i>0$ for $i\in S\setminus I$. Moreover, $c_{S,i}(w)=0=x_iw_i$ for $i\in I$. Hence $w_S(x)=w$ by Proposition~\ref{prop:wspace}, and \eqref{S-eq:dphizeta} follows as before. In particular, $\partial_i\varphi_S(x)>0$ for $i\in I$. As in the proof of Theorem~\ref{thm:localmin}(a), $w_S$ maps a neighbourhood of $x$ in the face $\{x_I=0\}$ diffeomorphically onto a neighbourhood of $w$ in $H_{S,I}$. Since $L$ is strictly convex on this affine set and $w$ is a critical point, the Hessian of $\varphi_S=L\circ w_S$ at $x$ with respect to the coordinates in $S\setminus I$ is positive definite. By the second-order sufficient condition, $x$ is a local minimizer of $(P_S)$.
\end{proof}

\section{Supplementary examples}\label{S-sec:sexamples}

This section collects the illustration of Example~\ref{exm:tie}, an instance with support loss for $\kappa>(n+1)/2$, an instance in which the KKT conditions fail and an instance with two local minimizers of $(P_S)$.

\begin{figure}[ht]
\centering
\begin{tikzpicture}
\begin{axis}[width=0.6\textwidth,height=4.2cm,xmin=0,xmax=1.5,ymin=0,ymax=1.05,axis lines=left,
  xlabel={$\theta_2$ \ ($\theta_1=0.5$)},ylabel={},tick label style={font=\footnotesize},label style={font=\footnotesize},
  xtick={0,0.5,1,1.5},ytick={0,0.5,1}]
\addplot[thick,domain=0:0.5,samples=40]{0.5*(1+1/(1+x)^2)};
\addplot[thick,domain=0.5:1.5,samples=2]{1/18};
\addplot[dashed,domain=0.5:1.5,samples=40]{0.5*(1+1/(1+x)^2)};
\addplot[dashed,domain=0:0.5,samples=2]{1/18};
\addplot[only marks,mark=*,mark size=1.6pt] coordinates {(0.5,0.0556)};
\addplot[only marks,mark=o,mark size=1.6pt] coordinates {(0.5,0.7222)};
\node[font=\footnotesize,anchor=south west] at (axis cs:0.02,0.92) {$\varphi_{\{2\}}$};
\node[font=\footnotesize,anchor=south east] at (axis cs:1.48,0.06) {$\varphi_{\{1\}}$};
\end{axis}
\end{tikzpicture}
\caption{Example~\ref{exm:tie} along $\theta=(0.5,\theta_2)$. The solid line is the upper-level objective $\varphi$. It equals $\varphi_{\{2\}}$ for $\theta_2<0.5$ and $\varphi_{\{1\}}$ for $\theta_2\ge0.5$. The dashed line is the value of the support that the lower level does not select. At the tie $\theta_2=0.5$, the optimistic selection gives the filled dot, and $\varphi$ is lower semicontinuous but not continuous.}
\label{S-fig:tie}
\end{figure}
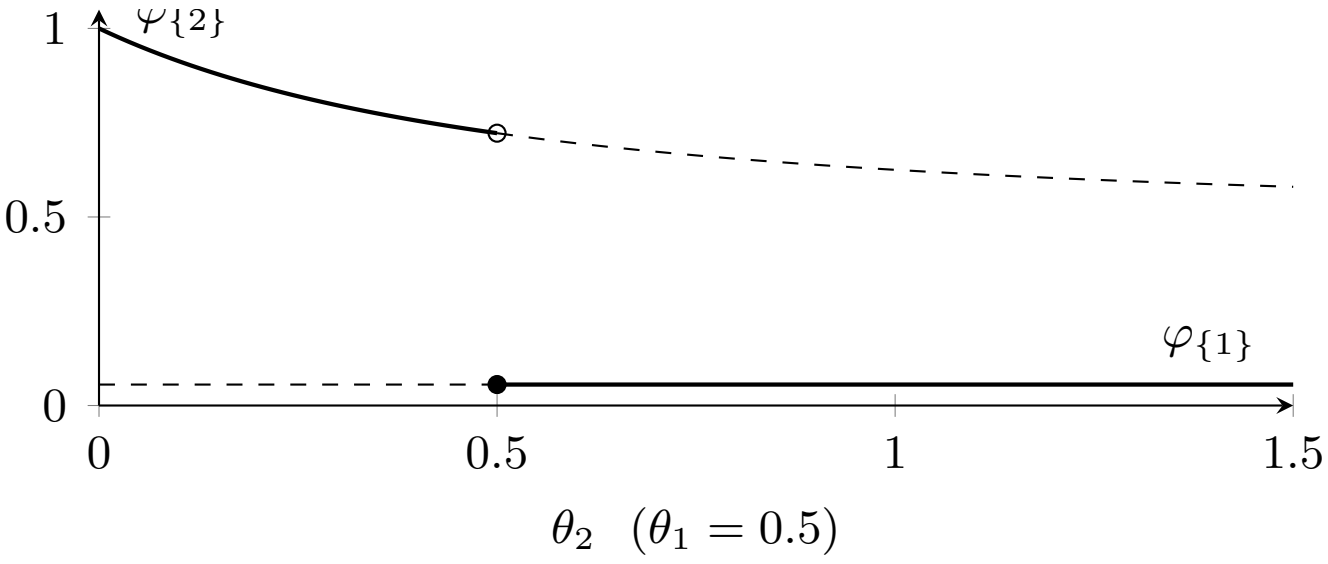

\paragraph{Illustration of Example~\ref{exm:tie}.} Figure~\ref{S-fig:tie} shows the jump of the optimistic objective across the tie line.

\begin{example}\label{S-exm:supportloss}
This example shows that support loss can occur for $\kappa>(n+1)/2$. Let $n=4$, $\kappa=3$, $m_{tr}=8$, with $X^{tr},t^{tr}$ drawn in this order with standard normal entries by NumPy's \texttt{default\_rng(11)}, and $U=\{1,2\}$. The two equations $X^{tr\top}_{U^c}r_U(\theta_U)=0$ have the solution $\theta_U=(5.1395,18.2517)$. At $\theta=(5.1395,18.2517,10^6,10^6)$, the supports $S=\{1,2,3\}$ and $T=\{1,2,4\}$ are both lower-level optimal, and $\hat w_S=\hat w_T=\hat w_U$. Hence $w_S$ loses a coordinate, and MFCQ fails at this point of $R_S$ (Theorem~\ref{prop:cq}).
\end{example}

\begin{example}\label{S-exm:cqfail}
Let $n=3$, $\kappa=2$, and choose training data with $X^{tr\top}X^{tr}=I_3+\tfrac12(e_1e_2^\top+e_2e_1^\top+e_1e_3^\top+e_3e_1^\top)$ and $X^{tr\top}t^{tr}=(1,\tfrac14,\tfrac14)^\top$. Let $X^{val}=I_3$, $t^{val}=(1,0,0)^\top$, $S=\{1,2\}$ and $T=\{1,3\}$. Near $\theta^*=(1,2,\tfrac12)$, $R_S$ is the plane $\{\theta_1=1\}$, and $\theta^\ast$ is a local minimizer of the region problem for $S$. However, $\nabla\varphi_S(\theta^*)\ne0$, no bound is active, and the only active constraint $f_S\le f_T$ has zero gradient. Hence MFCQ and the KKT conditions fail. The point $\theta^\ast$ is not a local minimizer of $\varphi$.
\end{example}

We verify these claims. One may take $X^{tr}=R$, the upper-triangular factor with $R^\top R$ equal to the given matrix, and $t^{tr}=R^{-\top}(1,\tfrac14,\tfrac14)^\top$. By Cramer's rule, $w_{S,2}(\theta)=\tfrac14(\theta_1-1)/\det M_S(\theta_S)$, so $\hat w_S=\hat w_T=(\tfrac12,0,0)$ on the plane $\theta_1=1$. Let $F(\theta_1,s)$ be the value of $f_S$ if the penalties on features $1$ and $2$ are $\theta_1$ and $s$. Then $f_S(\theta)=F(\theta_1,\theta_2)$. Since $X^{tr\top}_SX^{tr}_S=X^{tr\top}_TX^{tr}_T$ and $X^{tr\top}_St^{tr}=X^{tr\top}_Tt^{tr}$, the problem for $T$ is the same with $\theta_3$ instead of $\theta_2$, so $f_T(\theta)=F(\theta_1,\theta_3)$. By Lemma~\ref{lem:envelope}, $\partial F/\partial s=\tfrac12w_{S,2}(\theta_1,s)^2$. Hence $f_S(\theta)-f_T(\theta)=F(\theta_1,\theta_2)-F(\theta_1,\theta_3)=\int_{\theta_3}^{\theta_2}\tfrac12w_{S,2}(\theta_1,s)^2\,ds$. This is positive for $\theta_2>\theta_3$ and $\theta_1\ne1$. At $\theta^*=(1,2,\tfrac12)$ we have $f_{\{2,3\}}=0.59375>0.375=f_S=f_T$, so $\{2,3\}$ is not competitive near $\theta^*$. Hence, near $\theta^*$, $R_S$ coincides with the plane $\{\theta_1=1\}$, on which $\varphi_S$ is constant, and $\theta^*$ is a local minimizer. However, $\nabla\varphi_S(\theta^*)=\big(\tfrac14(1+\theta^*_2)/(2(1+\theta^*_2)-\tfrac14),0,0\big)=(0.1304,0,0)\ne0$, no bound is active, and the only active constraint has zero gradient. The KKT conditions therefore fail. The point $\theta^*$ is not a local minimizer of $\varphi$ itself. To see this, note that $T\in A^\ast(\theta^*)$, the region $R_T$ contains a full neighbourhood of $\theta^*$, and $\partial_{\theta_1}\varphi_T(\theta^*)=0.1364\ne0$, so Proposition~\ref{prop:locmin}(b) fails for $T$.

\begin{example}\label{S-exm:twomin}
This example shows that the bound $2^{\kappa-1}$ in Lemma~\ref{lem:signs}(b) is attained for $\kappa=2$. Let $t^{tr}=(3,1)^\top$ and $t^{val}=(-2,0)^\top$. Let $X^{tr}_S$ have the rows $(0,1)$ and $(-1,2)$, and let $X^{val}_S$ have the rows $(3,-2)$ and $(-3,1)$. Then $(P_S)$ has the two nondegenerate local minimizers $(0,5.474)$ and $(4.262,0)$. The corresponding coefficients $(-0.073,0.463)$ and $(0.224,1.090)$ have different signs in the first entry.
\end{example}

\section{Further numerical details}\label{S-sec:snum}

All computations were done in Python~3.13 with NumPy~2.5.3, SciPy~1.18.1 and scikit-learn~1.9.1. Code and raw results are available (see Declarations).

\subsection{Real data and baselines}\label{S-sec:num-real}
The data sets \emph{diabetes} ($442\times10$) and \emph{wine} ($178\times12$) are taken from scikit-learn. For \emph{wine}, the target is alcohol, and the features are the other attributes. The data sets \emph{concrete} \citep{S-yeh1998} ($1030\times8$), \emph{energy} \citep{S-tsanas2012} ($768\times7$) and \emph{red wine} \citep{S-cortez2009} ($1599\times11$) are taken from the UCI repository. For \emph{energy}, the target is the heating load. We omit the surface area, which is a linear combination of two other features. Each data set is split $30$ times at random into $50/25/25\%$ for training, validation and test. Features and target are standardized with training statistics.

The baselines pick a scalar ridge weight $\gamma$ from $11$ log-spaced values in $[10^{-3},10^2]$ by validation loss and enumerate the supports. HO-BS takes, for each $\gamma$, the lower-level best subset at $\theta\equiv\gamma$. It is the scalar class of Section~\ref{sec:restricted} on a grid. VS minimizes $\varphi_S(\gamma\mathbf1)$ over $(S,\gamma)$.

Since the splits overlap, we use the corrected resampled $t$-test of \citet{S-nadeau2003} with variance factor $1/30+n_{\rm test}/n_{\rm train}=1/30+0.5$. Here $n_{\rm train}$ counts only the training part, which is the more conservative choice. Table~\ref{S-tab:realfull} shows the results. After the Holm correction over the $20$ comparisons, all $p$-values equal $1$. At the exact solution, $703$ of the $1200$ penalties on the support are zero.

\begin{table}[ht]
\centering
\caption{Real data, means over $30$ splits. The MSE refers to the standardized target. The columns ``difference'' show the paired difference of the test MSE of the exact solution and the baseline ($\times10^3$) with the half-width of the $95\%$ confidence interval of the corrected resampled $t$-test. Negative values favour the exact solution. The column ``loc.'' shows the number of supports $S$ for which $(P_S)$ has a local minimizer, out of $\binom n\kappa$.}
\label{S-tab:realfull}
\resizebox{\textwidth}{!}{%
\begin{tabular}{@{}lrr|ccc|ccc|cc|rr@{}}
\toprule
 & & & \multicolumn{3}{c|}{validation MSE} & \multicolumn{3}{c|}{test MSE} & \multicolumn{2}{c|}{difference} & & \\
 & $n$ & $\kappa$ & exact & VS & HO-BS & exact & VS & HO-BS & VS & HO-BS & loc. & $\binom n\kappa$ \\
\midrule
diabetes & 10 & 3 & 0.517 & 0.523 & 0.540 & 0.556 & 0.561 & 0.560 & $-5.1\pm33.3$ & $-3.9\pm45.7$ & 81.4 & 120 \\
diabetes & 10 & 5 & 0.488 & 0.497 & 0.510 & 0.543 & 0.548 & 0.531 & $-4.5\pm25.8$ & $+12.2\pm41.7$ & 122.8 & 252 \\
wine & 12 & 3 & 0.449 & 0.455 & 0.512 & 0.524 & 0.521 & 0.512 & $+3.1\pm38.3$ & $+11.8\pm130.9$ & 120.8 & 220 \\
wine & 12 & 5 & 0.427 & 0.437 & 0.521 & 0.527 & 0.526 & 0.530 & $+1.4\pm76.5$ & $-3.0\pm135.8$ & 210.5 & 792 \\
concrete & 8 & 3 & 0.509 & 0.513 & 0.515 & 0.542 & 0.542 & 0.529 & $+0.7\pm11.0$ & $+12.8\pm53.9$ & 51.0 & 56 \\
concrete & 8 & 5 & 0.385 & 0.390 & 0.391 & 0.408 & 0.408 & 0.407 & $-0.1\pm12.8$ & $+1.1\pm16.3$ & 45.0 & 56 \\
energy & 7 & 3 & 0.090 & 0.090 & 0.091 & 0.094 & 0.094 & 0.092 & $+0.5\pm2.5$ & $+2.5\pm7.5$ & 23.3 & 35 \\
energy & 7 & 5 & 0.084 & 0.085 & 0.086 & 0.087 & 0.087 & 0.087 & $+0.2\pm3.3$ & $+0.2\pm3.1$ & 10.9 & 21 \\
red wine & 11 & 3 & 0.668 & 0.669 & 0.677 & 0.693 & 0.697 & 0.689 & $-3.7\pm19.4$ & $+3.7\pm24.3$ & 125.4 & 165 \\
red wine & 11 & 5 & 0.651 & 0.654 & 0.664 & 0.681 & 0.686 & 0.675 & $-5.0\pm22.7$ & $+6.4\pm22.3$ & 275.3 & 462 \\
\bottomrule
\end{tabular}}
\end{table}

\subsection{Checks of the procedure and of the theory}\label{S-sec:num-checks}

\paragraph{Exact solution.} We compared the procedure of Section~\ref{sec:exact} with multistart local minimization of $\varphi_S$ over all supports $S$. We used $60$ random instances with $n=6$ and $\kappa\le\min(4,m_{tr})$, $m_{tr}\le8$, and eight instances from the real data. Up to rounding errors, the multistart value was never below the computed value of $\mathrm{val}$. On some random instances, however, it remained up to $20\%$ above $\mathrm{val}$. We used five starting points per support for the random instances. The local solver returned $2832$ stationary points with penalties below $8\cdot10^3$, and all of them were in the list of Proposition~\ref{prop:exact}(b). On $400$ further random instances of the same type, raising the penalties as in the proof of Theorem~\ref{thm:coeff} reproduced $\mathrm{val}$ up to a relative error of $10^{-11}$. In $34$ of these instances, the minimizer of $L$ over $F$ had fewer than $\kappa$ nonzero entries.

\paragraph{Penalties and signs.} On $200$ random instances with $n=5$ and $\kappa\le3$, we chose the penalties as in the proof of Theorem~\ref{thm:coeff}(b) with $\tau=10^9$, both for ridge and for weighted $\ell_1$ penalties. In both cases, the value of $L$ agreed with $\mathrm{val}$ up to a relative error of $1.5\cdot10^{-8}$. We repeated this check for the logistic loss on $60$ random instances with $n=4$, $\kappa\le4$, $m_{tr}=60$ and $\tau=10^7$. For random vectors $w\in F$, the lower-level solutions agreed with $w$ up to an error of $2\cdot10^{-6}$ for both penalties. We also checked Theorem~\ref{thm:coeff}(d) on random instances with $n=4$ and $\kappa=2$, for $130$ local minimizers of $L$ over $F$ with the squared and $88$ with the logistic training loss. For ridge, $\ell_1$ and elastic-net penalties and $\tau=10^9$, no random change of the penalties decreased the upper-level objective. For Theorem~\ref{thm:coeff}(e), we used $400$ random vectors $w\in F$, half of them for the logistic loss. With $\ell_1$ penalties from the proof and explicit bounds $B$, the lower-level solution was $w$ up to an error of $5\cdot10^{-13}$. On $40$ random instances with three folds, the best of $450$ random penalties was $1\%$ to $25\%$ above the lower bound for cross-validation in Section~\ref{sec:restricted}. On $20\,000$ random problems $(P_S)$ with $\kappa\le4$, the sign conditions of Lemma~\ref{lem:signs} were never violated. In this experiment, the largest number of local minimizers was two. Three local minimizers are possible for $\kappa=3$. This happens for $t^{tr}=(4,-1,5)^\top$, $t^{val}=(0,2,-1)^\top$,
\[
X^{tr}_S=\begin{pmatrix}-3&2&-1\\-3&4&-1\\-2&1&-2\end{pmatrix}\quad\text{and}\quad X^{val}_S=\begin{pmatrix}-5&-2&0\\-5&8&-2\\26&4&0\end{pmatrix}.
\]
The minimizers are approximately $(197,17.4,44.86)$, $(260.94,0,5.06)$ and $(0,11.15,0)$.

\paragraph{Jumps and three-way ties.} For $40$ noise instances ($n=6$, $\kappa=2$, $m_{tr}=m_{val}=30$), we considered one random log-uniform segment in $[10^{-2},10^3]^6$ each. Region boundaries were found on $25$ segments. There are $38$ boundaries, and $\varphi$ jumps there by $0.039$ to $4.09$. The third-best support was always worse by at least $7\cdot10^{-4}$ in the lower-level value (cf.\ Theorem~\ref{thm:restricted}(c)). For two penalty groups, we computed $415$ three-way ties on random data with $n\le6$. The two tie gradients were linearly independent at all of them (cf.\ Lemma~\ref{lem:generictie}(c)).

\paragraph{Logistic and Poisson loss.} We repeated the checks of Sections~\ref{sec:structure} and~\ref{sec:restricted} for the logistic loss with targets in $(0,1)$ and for the Poisson loss. On $400$ random instances, the derivative of the residual with respect to $t^{tr}$ and its rank agreed with Lemma~\ref{lem:rank}. At $60$ points with support loss for $n=4$ and $\kappa=3$, all directions constructed in the proof of Theorem~\ref{thm:kktgeneric} led into the region. On $543$ random problems $(P_S)$ with $\kappa\le3$, we found $180$ local minimizers. All of them were nondegenerate and had no zero entry. At $74$ three-way ties for two and three penalty groups, the two tie gradients were linearly independent.

\paragraph{Cross-validation.} We checked Theorem~\ref{thm:cv} for the squared losses. In $600$ random instances with $K\le4$, $\kappa\le2$ and blocks of $\min(n,3\kappa(K-1))$ rows, we chose three supports in every fold. The corresponding gradients of the lower-level value differences with respect to $t$ were always linearly independent. For $K=2$, $n=5$ and $\kappa=2$, we computed $314$ solutions of region problems at which ties occur, for $p\in\{1,2,n\}$. LICQ held at all of them. For the scalar class, the $124$ jump points in $60$ random instances were pairwise different.

\subsection{The scalar path on real data}\label{S-sec:num-scalar}
For the ten settings of Section~\ref{sec:exact} ($300$ splits), we computed the lower-level optimal supports of the scalar class on $3001$ log-spaced values of $\gamma\in[10^{-3},10^2]$. The region boundaries were located by bisection on $f_S-f_T$ (script \texttt{scalar\_real.py}). Two boundaries within one grid cell would be missed by this procedure. In $160$ of the $300$ runs the optimal support changes at least once ($256$ boundaries, at most $4$ per run). In the other $140$ runs, among them all $30$ splits of concrete with $\kappa=3$, a single support is optimal throughout. At every boundary, $\varphi^E$ jumps by $6\times10^{-5}$ to $0.92$ times its minimal value (median $0.036$). The third-best support is worse in the lower-level value by at least $5\times10^{-3}$. In $40$ runs the minimizer of $\varphi^E$ over this range lies at a region boundary. In all $40$ runs, the derivative of $\gamma\mapsto\varphi_S(\gamma\mathbf1)$ is nonzero there for the selected support $S$. The continuous minimum of $\varphi^E$ lies below the HO-BS grid value in $180$ runs, but only by $0.28\%$ on average over these runs (at most $12.7\%$).

\subsection{A gradient method for feature-wise penalties}\label{S-sec:num-local}
The method minimizes $\varphi_S$ over the penalties on the lower-level optimal support $S$ by L-BFGS-B with the gradient from Proposition~\ref{thm:adjoint}. The penalties outside $S$ are not changed. A step is accepted if the upper-level value decreases for an exact solution of the lower level. Otherwise, the step is halved. The method stops if $S$ remains optimal after a full step or if no decrease is found. The random starting points are log-uniform in $[10^{-3},10^2]^n$. A run finds the optimal value if the relative deviation from $\mathrm{val}$ is below $10^{-6}$. For single random starting points, this holds for $54\%$ of the runs of the method. With $50$ starting points, the optimal value is found in $216$ of the $300$ runs, and the best value is larger by at most $8.5\%$. The value of HO-BS is larger than $\mathrm{val}$ by $5.6\%$ on average. Random search with $1000$ points finds the optimal value in $10$ runs, and its best value is larger by $1.9\%$ on average.

\subsection{Larger instances}\label{S-sec:num-scale}

\paragraph{Data.} The synthetic data follow \citep{S-bertsimas2016}. The rows of $X^{tr}$ and $X^{val}$ are independent normal vectors with covariances $0.5^{|i-j|}$. The true coefficient vector has $\kappa$ equally spaced entries equal to one, and the signal-to-noise ratio is one. We use $m_{tr}=100$ and $m_{val}=50$ for $n\le50$, and $m_{tr}=200$ and $m_{val}=100$ for $n=100$. The second type of instance is the diabetes data with all squares and pairwise products of the features, as in \citep{S-bertsimas2016}. The square of the binary feature is omitted, so $n=64$. We use random splits into training and validation data with $m_{tr}=221$ and $m_{val}=110$.

\paragraph{Implementation.} The pruned enumeration is written in C (gcc~13.3) and called from Python. Problem \eqref{eq:miqp} is solved by SCIP~10.1.1 and by Gurobi~14.0 with default parameters, one thread and a relative gap of $10^{-6}$. For SCIP, the objective is written as a second-order cone constraint in $R w-Q^\top t^{val}$, where $X^{val}=QR$ is a QR factorization. All runs were made on an Intel Xeon processor with $2.8$~GHz. On $300$ random instances and on all $300$ runs of Sect.~\ref{S-sec:num-real}, the pruned enumeration agreed with the full enumeration up to a relative error of $2\cdot10^{-14}$.

\paragraph{Results.} In all runs of Table~\ref{tab:scale}, the best value found by the solvers was not below the value of the pruned enumeration, up to a relative deviation of $7\cdot10^{-9}$. For the instances that were not solved within the time limit, the relative gap was between $0.14$ and $0.78$ for SCIP and between $0.14$ and $0.43$ for Gurobi. In $42$ of the $45$ runs, the initial value was not improved. Hence most of the time is needed for the proof of optimality. Both solvers accepted the starting point in all runs. In earlier runs without a starting point, SCIP solved one instance with $n=50$ and $\kappa=5$, and otherwise the numbers of solved instances were the same. For three of the five instances with $n=100$, the best value of SCIP was then $21\%$ to $49\%$ above the optimal value. We did not tune the solvers. Tighter bounds or a stronger formulation could improve their results. The time limit does not include the time for the initial value, which was at most $10$ seconds. In Table~\ref{tab:scale}, only the times of the enumeration include it.

\subsection{Test error}\label{S-sec:num-role}

\paragraph{Real data.} We use the splits of Sect.~\ref{S-sec:num-real}. For the experiments with fewer validation data, we keep the training and test data and use only the first $10\%$ or $5\%$ of all data from the validation part, but at least $2\kappa$ points. Without the lower level, the coefficients minimize $L$ subject to $\|w\|_0\le\kappa$. The method ``training only'' is best-subset selection on the training data without penalties. Table~\ref{S-tab:role} is based on the ratio of the two test errors, averaged over all $300$ runs. It also shows in how many of the $10$ settings the exact solution has the smaller mean test error, and the smallest $p$-value of the corrected resampled $t$-test over the settings.

\begin{table}[ht]
\centering
\caption{Mean reduction of the test error compared with the problem without lower level, and comparison of the exact solution with the other methods. The entries ``wins'' show the number of settings out of $10$ in which the exact solution has the smaller mean test error, and the smallest $p$-value.}
\label{S-tab:role}
\footnotesize
\begin{tabular}{@{}r@{\quad}rrrr@{\qquad}rrr@{}}
\toprule
validation & \multicolumn{4}{c}{reduction of the test error} & \multicolumn{3}{c}{wins against} \\
data & exact & VS & HO-BS & training & no lower l. & HO-BS & training \\
\midrule
$25\%$ & $3.5\%$ & $3.3\%$ & $4.2\%$ & $3.6\%$ & $9$ ($0.30$) & $2$ ($0.50$) & $3$ ($0.64$) \\
$10\%$ & $11.7\%$ & $11.5\%$ & $15.0\%$ & $15.1\%$ & $10$ ($0.16$) & $0$ ($0.19$) & $0$ ($0.25$) \\
$5\%$ & $23.1\%$ & $22.6\%$ & $28.3\%$ & $28.7\%$ & $10$ ($0.09$) & $0$ ($0.14$) & $0$ ($0.18$) \\
\bottomrule
\end{tabular}
\end{table}

\paragraph{Simulation.} The rows of all design matrices are independent normal vectors of length $n=10$ with covariances $0.3^{|i-j|}$. The true coefficients are $1$ for the first four features and $0$ otherwise, and the noise is normal with variance $4$. In the training data, the first two coefficients are $1+\alpha$, and the fifth and the sixth coefficient are $\beta$. We use $m_{tr}=200$, $\kappa=4$, $5000$ test points and $100$ repetitions. Table~\ref{S-tab:shiftfull} shows the results. We chose this design to illustrate when feature-wise penalties help, and we did not optimize it further. Without bias, HO-BS is better. For $\alpha=\beta=1$, the exact solution is better for all three values of $m_{val}$. For $\alpha=1$ and $\beta=0$, it is better for $m_{val}\ge50$. With $m_{val}=200$, the lower level is hardly needed.

\begin{table}[ht]
\centering
\caption{Simulation with biased training data. Mean test error minus noise variance over $100$ repetitions. The column ``training only'' shows best-subset selection on the training data.}
\label{S-tab:shiftfull}
\footnotesize
\begin{tabular}{@{}rrrrrrrr@{}}
\toprule
$\alpha$ & $\beta$ & $m_{val}$ & exact & VS & HO-BS & without lower level & training only \\
\midrule
$0$ & $0$ & $20$ & $0.709$ & $0.849$ & $0.138$ & $3.361$ & $0.082$ \\
$0$ & $0$ & $50$ & $0.275$ & $0.292$ & $0.094$ & $0.756$ & $0.081$ \\
$0$ & $0$ & $200$ & $0.084$ & $0.075$ & $0.075$ & $0.091$ & $0.080$ \\
$0.5$ & $0.5$ & $20$ & $1.007$ & $1.331$ & $0.264$ & $3.361$ & $1.126$ \\
$0.5$ & $0.5$ & $50$ & $0.419$ & $0.536$ & $0.208$ & $0.756$ & $1.125$ \\
$0.5$ & $0.5$ & $200$ & $0.085$ & $0.128$ & $0.193$ & $0.091$ & $1.123$ \\
$1$ & $0$ & $20$ & $0.950$ & $1.716$ & $0.666$ & $3.361$ & $2.674$ \\
$1$ & $0$ & $50$ & $0.401$ & $1.053$ & $0.633$ & $0.756$ & $2.687$ \\
$1$ & $0$ & $200$ & $0.089$ & $0.748$ & $0.625$ & $0.091$ & $2.666$ \\
$1$ & $1$ & $20$ & $1.341$ & $1.958$ & $2.082$ & $3.361$ & $5.582$ \\
$1$ & $1$ & $50$ & $0.481$ & $1.190$ & $2.053$ & $0.756$ & $5.587$ \\
$1$ & $1$ & $200$ & $0.090$ & $0.716$ & $2.015$ & $0.091$ & $5.566$ \\
\bottomrule
\end{tabular}
\end{table}

\end{document}